\documentclass[11pt,a4paper,reqno]{amsart}
\usepackage[T1]{fontenc}
\usepackage{lmodern}
\usepackage{amssymb,mathtools}
\usepackage[width=154mm,height=242mm,headsep=5mm,headheight=14pt,centering]{geometry}
\usepackage[expansion=false]{microtype}
\usepackage{enumitem}
\newcommand{\red}{\mathrm{red}}

\usepackage[bookmarksnumbered=true,hidelinks,pdfdisplaydoctitle=true]{hyperref}
\setlist[enumerate,1]{label=\textup{(\arabic*)},leftmargin=2.4em,itemsep=0pt,topsep=2pt}
\allowdisplaybreaks[1]
\numberwithin{equation}{section}
\newtheorem{mainthm}{Theorem}
\newtheorem{maincor}[mainthm]{Corollary}
\newtheorem{proposition}{Proposition}[section]
\newtheorem{theorem}[proposition]{Theorem}
\newtheorem{lemma}[proposition]{Lemma}
\newtheorem{corollary}[proposition]{Corollary}
\theoremstyle{remark}
\newtheorem{example}[proposition]{Example}
\newtheorem{remark}[proposition]{Remark}

\hypersetup{pdftitle={Zhu's algebra and C2-cofiniteness of vertex operator
algebras},
 pdfsubject={Vertex operator algebras, Zhu's algebra, rationality and C2-cofiniteness},
 pdfkeywords={17B69, vertex operator algebra, Zhu's algebra, C2-cofiniteness}}
\newcommand{\C}{\mathbb C}
\newcommand{\Z}{\mathbb Z}

\newcommand{\N}{\mathbb N}
\newcommand{\vac}{\mathbf 1}
\newcommand{\cfv}{\omega}
\newcommand{\G}{\mathcal G}
\newcommand{\A}{\mathcal A}
\newcommand{\Op}{\widetilde O}
\newcommand{\iu}{\mathrm i}
\newcommand{\e}{\mathrm e}
\newcommand{\dbrack}[1]{[\![#1]\!]}
\newcommand{\arxiv}[1]{\href{https://arxiv.org/abs/#1}{arXiv:\nolinkurl{#1}}}
\DeclareMathOperator{\Hom}{Hom}
\DeclareMathOperator{\Id}{Id}
\DeclareMathOperator{\Res}{Res}
\DeclareMathOperator{\gr}{gr}
\DeclareMathOperator{\tr}{tr}
\DeclareMathOperator{\wt}{wt}
\DeclareMathOperator{\rk}{rank}
\DeclareMathOperator{\Span}{span}
\DeclareMathOperator{\rad}{rad}
\DeclareMathOperator{\X}{Specm}

\title[Zhu's algebra and $C_2$-cofiniteness]
{Zhu's algebra and $C_2$-cofiniteness\\ of vertex operator algebras}

\begin{document}
\setlength{\abovedisplayskip}{6pt plus 2pt minus 3pt}
\setlength{\belowdisplayskip}{6pt plus 2pt minus 3pt}
\setlength{\abovedisplayshortskip}{2pt plus 2pt}
\setlength{\belowdisplayshortskip}{4pt plus 2pt minus 2pt}

\author{Chongying Dong}
\address{Department of Mathematics, University of California, Santa Cruz, CA 95064}
\email{dong@ucsc.edu}

\author{Xu Gao}
\address{Department of Mathematics, School of Sciences, Shanghai Maritime University, Shanghai 201306, China}
\email{gaoxu@shmtu.edu.cn}

\author{Li Ren}
\address{Department of Mathematics, Sichuan University, Chengdu 610064, China}
\email{renl@scu.edu.cn}

\author{Yiyi Zhu}
\address{School of Mathematics and Statistics, Guangdong University of Technology, Guangzhou 510520, China}
\email{yzhu51@gdut.edu.cn}

\begin{abstract}
Let $V$ be a simple vertex operator algebra of CFT type with a finite set of
strong generators. We prove that $V$ is $C_2$-cofinite if and only if Zhu's
algebra $A(V)$ is finite dimensional. As a consequence, $V$ is rational if
and only if it is regular. If $V$ is also self-contragredient, then $V$ is
rational if and only if $A(V)$ is finite dimensional and semisimple. For each
closed point $p$ of the associated variety of $V$, we construct a simple
M\"obius vertex algebra $\A_p$ and express its graded dimension in terms of
the ranks of the bilinear forms $(a,b)\mapsto p(a_{n-1}b)$, $n\geq1$.
By comparing the characters of $V$ and $\A_p$, we show that every such $p$
factors through $\gr A(V)$ if the class $[\omega]$ is algebraic in
$A(V)$. In this case the canonical map $R(V)\to\gr A(V)$ induces an
isomorphism after reduction. If $V$ is rational, we also estimate the
dimensions of the associative algebras $A_n(V)$ and the bimodules $A_{n,m}(V)$.
\end{abstract}
\maketitle

\section{Introduction}\label{sec:introduction}

Does rationality of a vertex operator algebra $V$ imply
$C_2$-cofiniteness? This is a well-known conjecture in the theory of
vertex operator algebras (see \cite{SZ,Z}). The purpose of this paper
is to give an affirmative answer to this question when $V$ is simple,
of CFT type and finitely strongly generated. In fact, we prove that
for such a $V$, $C_2$-cofiniteness is equivalent to finite
dimensionality of Zhu's algebra $A(V)$.

Recall that Zhu \cite{Z} associated to $V$ an associative algebra
$A(V)$ and established a one-to-one correspondence between the
equivalence classes of irreducible admissible $V$-modules and those
of irreducible $A(V)$-modules. Another algebra associated to $V$ is
the commutative Poisson algebra
\[
  R(V)=V/C_2(V),\qquad C_2(V)=\Span\{a_{-2}b\mid a,b\in V\}.
\]
We say that $V$ is \emph{$C_2$-cofinite} if $\dim R(V)<\infty$.
The $C_2$-cofiniteness condition plays an important role in the
study of trace functions and modular invariance \cite{DLM3,H1,Z}.

For $n\geq0$, let $F_nA(V)$ be the image of $\bigoplus_{j=0}^nV_j$ under
the canonical projection $V\to A(V)$, and set $F_{-1}A(V)=0$.
The conformal weight filtration of $A(V)$ gives rise to a
surjective homomorphism of graded Poisson algebras
\cite[Proposition~3.3]{ALY}
\begin{equation}\label{eta}
  \begin{aligned}
    \eta_V\colon R(V)&\longrightarrow\gr A(V),\\
    a+C_2(V)&\longmapsto [a]+F_{n-1}A(V),\qquad a\in V_n,
  \end{aligned}
\end{equation}
where $[a]=a+O(V)$ and
\[
  \gr A(V)=\bigoplus_{n\geq0}F_nA(V)/F_{n-1}A(V).
\]
It follows immediately that $A(V)$ is finite dimensional if $V$ is
$C_2$-cofinite. On the other hand, $\eta_V$ need not be injective
even if $V$ is rational and $C_2$-cofinite \cite{GG}. It is therefore
natural to ask whether every element of $\ker\eta_V$ is nilpotent,
or equivalently, whether $\eta_V$ induces an isomorphism after
passing to the reduced algebras.

Let $X_V=\X R(V)$ be the associated variety of $V$. We identify a
closed point $p\in X_V$ with the corresponding algebra homomorphism
$R(V)\to\C$ and denote its composition with $V\to R(V)$ also by $p$.
Write $\bar a=a+C_2(V)$ for $a\in V$, so that
$\bar a\bar b=\overline{a_{-1}b}$ and
$\{\bar a,\bar b\}=\overline{a_0b}$. Let $\omega$ be the conformal
vector of $V$. For a commutative algebra $B$, we denote its
reduction by $B_{\red}=B/\sqrt{(0)}$.

\begin{samepage}
Our main result is the following.

\begin{mainthm}\label{main}
Let $V$ be a simple, finitely strongly generated vertex operator
algebra of CFT type. Then the following statements are equivalent.
\begin{enumerate}[label=\textup{(\roman*)}]
  \item $\dim A(V)<\infty$.
  \item $V$ is $C_2$-cofinite.
\end{enumerate}
More generally, if $[\omega]$ is algebraic in $A(V)$, then $\eta_V$
induces an isomorphism
\[
  R(V)_{\red}\xrightarrow{\ \sim\ }(\gr A(V))_{\red}.
\]
In this case $\bar\omega$ is nilpotent in $R(V)$, and for each
$p\in X_V$ there is a $b\in V$ such that $p(L(0)a)=p(b_0a)$ for
all $a\in V$.
\end{mainthm}
\end{samepage}

The last assertion of Theorem~\ref{main} says that at $p$ the
Euler vector field agrees with the Hamiltonian vector field of
$\bar b$. The choice of $b$ may depend on $p$.

We point out that we do not assume that $V$ is self-contragredient
or that $A(V)$ is semisimple. Recall that $V$ is \emph{rational} if
every admissible $V$-module is completely reducible. We call $V$
\emph{regular} if every weak $V$-module is a direct sum of irreducible
ordinary $V$-modules \cite{DLM1}. We have the following consequence of
Theorem~\ref{main}.

\begin{maincor}\label{regular}
Let $V$ be as in Theorem~\ref{main}. Then $V$ is rational if and only
if $V$ is regular. In particular, if $V$ is rational, then
$\Omega(M)\ne0$ for any nonzero weak $V$-module $M$, where
$\Omega(M)$ is defined in Section~\ref{prelim}.
\end{maincor}

\begin{proof}
If $V$ is rational, then $A_n(V)$ is finite dimensional and semisimple
for all $n\geq0$ \cite[Theorem~4.10]{DLM2}. Taking $n=0$ and using
Theorem~\ref{main}, we see that $V$ is $C_2$-cofinite.
The equivalence now follows from \cite[Theorem~4.5]{ABD}. The last
assertion follows since the lowest weight space of any irreducible
ordinary summand of $M$ is contained in $\Omega(M)$.
\end{proof}

Theorem~\ref{main} and a result of McRae \cite{McR} give the
following rationality criterion.

\begin{maincor}\label{semisimplecriterion}
Let $V$ be as in Theorem~\ref{main} and assume that $V$ is
self-contragredient. Then $V$ is rational if and only if $A(V)$ is
finite dimensional and semisimple. In this case $V$ is strongly
rational.
\end{maincor}

\begin{proof}
The necessity follows from \cite[Theorem~4.10]{DLM2}. Conversely, if
$A(V)$ is finite dimensional and semisimple, then $V$ is $C_2$-cofinite
by Theorem~\ref{main} and rational by
\cite[Main Theorem~3 and Corollary~5.19]{McR}.
\end{proof}

Dong and Zhang \cite[Theorem~2]{DZ} proved that $V$ is finitely
generated if the image of the conformal vector in $A(V)$ is algebraic.
In particular, a rational vertex operator algebra is finitely
generated. For Theorem~\ref{main} we need finite \emph{strong}
generation. That is, $V$ is spanned by the vectors
\[
  a^1_{-n_1}\cdots a^k_{-n_k}\vac,\qquad n_i\geq1,\quad k\geq0,
\]
where the $a^i$ belong to a fixed finite set of homogeneous vectors.
Equivalently, $R(V)$ is finitely generated as a commutative algebra
\cite[Corollary~2.6.2]{A1} (see also \cite{GN,KL,L4}). It remains to
determine whether rationality alone implies finite strong generation.

Song and Zeng \cite[Theorem~1.2]{SZ} proved that $\eta_V$
is an isomorphism if $V$ is classically free and deduced
$C_2$-cofiniteness in the rational case. Sun and Yang
\cite[Theorems~1.1 and~1.3]{SuY} obtained classification and
$C_2$-cofiniteness results for rational vertex operator algebras of
OZ type strongly generated by $V_2$ and for those of CFT type generated
by $V_1$. Liu \cite{Liu} proved that a finitely strongly generated
rational vertex operator algebra of CFT type whose irreducible
admissible modules are $C_1$-cofinite is $C_2$-cofinite.
For a simple unitary vertex operator algebra, Dong, Ren, Xu and Zhu
\cite[Theorem~1]{DRXZ} proved that algebraicity of $[\omega]$ in
$A(V)$ implies $C_2$-cofiniteness without the assumption of finite
strong generation. In Theorem~\ref{main} we impose no restriction
on the weights of the strong generators and make no assumption on
the irreducible $V$-modules.

\pdfbookmark[2]{Outline of the proof of Theorem \ref{main}}{outline-main}
We now explain the main ideas in the proof of Theorem~\ref{main}.
Arakawa \cite[Conjecture~1]{A2} conjectured that the closed embedding
\[
  \eta_V^*\colon\X(\gr A(V))\hookrightarrow X_V
\]
induced by \eqref{eta} is an isomorphism of varieties for $V$ as in
Theorem~\ref{main}. We prove this conjecture whenever the conformal
class $[\omega]$ satisfies a nonzero polynomial over $\C$.
Indeed, since $R(V)$ is finitely generated and $\eta_V$ is surjective,
the Nullstellensatz reduces the isomorphism in
Theorem~\ref{main} to showing that
\begin{equation}\label{pointgoal}
  p(\ker\eta_V)=0\qquad(p\in X_V).
\end{equation}
This means precisely that every $p$ factors through $\gr A(V)$.
Equivalently, $\ker\eta_V$ is contained in the nilradical of $R(V)$.

To see how this gives the equivalence in Theorem~\ref{main}, suppose
for the moment that $\dim A(V)<\infty$. Then $[\omega]$ is algebraic
and every homogeneous element of positive degree in $\gr A(V)$ is
nilpotent. Thus $\X(\gr A(V))$ consists of the single point given by
projection onto degree zero. Its image under $\eta_V^*$ is the origin
$\varepsilon$ of $X_V$. It follows from \eqref{pointgoal} that
$X_V=\{\varepsilon\}$. Hence each homogeneous generator of positive
degree of $R(V)$ is nilpotent by the Nullstellensatz. Since we may
choose finitely many such generators, $R(V)$ is finite dimensional.

Assume now that $[\omega]$ is algebraic in $A(V)$ and fix $p\in X_V$.
We first explain the difficulty in proving \eqref{pointgoal}. Since
$\ker\eta_V$ is homogeneous, it suffices to show that $p(a)=0$ for
$a\in V_n$ such that $\eta_V(\bar a)=0$. By the definition of
$\eta_V$, we have a relation
\begin{equation}\label{intro:relation}
  a-v=\sum_i a^i\circ b^i,\qquad v\in\bigoplus_{j<n}V_j,
\end{equation}
where $a^i,b^i$ are homogeneous vectors of $V$. Recall that for
homogeneous $u,w\in V$,
\[
  u\circ w=\sum_{j\geq0}\binom{\wt u}{j}u_{j-2}w.
\]
The term of highest possible conformal weight in $u\circ w$ is
$u_{-2}w$, which belongs to $C_2(V)$ and is therefore annihilated
by $p$. However, the terms of highest weight in the circle products
on the right-hand side of \eqref{intro:relation} may cancel.
Consequently, the weight-$n$ component of the relation need not
belong to $C_2(V)$, and the vanishing of $p(a)$ does not follow
directly from the defining property of $p$.

We introduce a parameter $t$ and consider the deformed circle product
\[
  u\circ_t w=\Res_z\frac{(1+tz)^{\wt u}}{z^2}Y(u,z)w.
\]
In particular, $u\circ_0 w=u_{-2}w$ and $u\circ_1 w=u\circ w$.
Writing $H=L(0)$, we have
\[
  t^{\wt u+\wt w+1-H}(u\circ w)=u\circ_t w.
\]
Applying $t^{N-H}$ to \eqref{intro:relation}, for a sufficiently
large integer $N$, we obtain
\begin{equation}\label{intro:homogeneous}
  t^{N-n}\bigl(a+O(t)\bigr)
   =\sum_i t^{N-\wt a^i-\wt b^i-1}\,a^i\circ_t b^i,
\end{equation}
where $O(t)$ denotes an element of $tV[t]$. If $N>n$, specialization
at $t=0$ gives no information about $a$. This suggests lifting $p$
to a $\C$-linear map
\[
  \psi_s\colon V\longrightarrow\C\dbrack{s}
\]
satisfying
\begin{equation}\label{eq:formal-lifting}
  \psi_0=p,\qquad \psi_s(u\circ_{s^2}w)=0\qquad(u,w\in V),
\end{equation}
where $\psi_0$ denotes the constant term of $\psi_s$ and $\psi_s$
is extended $\C[s]$-linearly to $V[s]$. Indeed, substituting $t=s^2$
in \eqref{intro:homogeneous} and applying $\psi_s$, we obtain
\[
  s^{2(N-n)}\psi_s\bigl(a+O(s^2)\bigr)=0.
\]
Since $\C\dbrack{s}$ is an integral domain, we can cancel the common
power of $s$ and take the constant term to obtain $p(a)=0$. Thus the
proof of \eqref{pointgoal} reduces to the construction of the formal
lift $\psi_s$.

The first step towards constructing $\psi_s$ is to introduce a
grading adapted to the point $p$. To motivate this construction,
suppose that $W=\bigoplus_{d\geq0}W(d)$ is a nonnegatively
integrally graded vertex algebra with $W(0)=\C\vac$, equipped with
a grading operator $H_W$. Suppose further that there exists a linear
functional $\ell$ on the Zhu quotient of $W$ satisfying
$\ell([\vac])=1$. Regarding $\ell$ also as a linear functional on
$W$ via the canonical projection, we have
\[
  \ell(\vac)=1,\qquad \ell(u\circ w)=0\qquad(u,w\in W).
\]
The grading of $W$ provides a natural way of deforming the projection
onto its degree-zero subspace. Namely, for $u\in W(d)$, set
\[
  \ell_t(u)=t^d\ell(u),
\]
and extend $\ell_t$ linearly to $W$. Equivalently,
$\ell_t=\ell\circ t^{H_W}$. For homogeneous $u\in W(d)$ and
$w\in W(d')$, the weight formula
$\wt(u_{j-2}w)=d+d'+1-j$ gives
\begin{align*}
  \ell_t(u\circ_t w)
    &=\sum_{j\geq0}\binom dj t^j t^{d+d'+1-j}\ell(u_{j-2}w)\\
    &=t^{d+d'+1}\ell(u\circ w)=0.
\end{align*}
Moreover, the constant term of $\ell_t$ is precisely the projection
$\varepsilon_W$ onto degree zero. Thus
\[
  \ell_0=\varepsilon_W,\qquad \ell_t(u\circ_t w)=0.
\]
These are analogous to the two properties required of $\psi_s$
in \eqref{eq:formal-lifting}.

Applied to $V$ with its original conformal grading, this construction
lifts only the origin $\varepsilon$. How can we use it to lift an
arbitrary point $p\in X_V$? We shall construct a graded vertex
algebra $\A_p$ for which $p$ induces the projection onto degree zero.

For this purpose, observe that
\[
  p(Y(a,z)b)=p(a)p(b)+\sum_{n\geq1}p(a_{n-1}b)z^{-n}
  \qquad(a,b\in V).
\]
The constant term is determined by the product in $R(V)$. We use
the coefficients of the negative powers of $z$ to define a
filtration of $V$. For $i\geq1$, set
\[
  E_i=\{a\in V\mid p(a_m V)=0\ \text{for }m+1<i\}.
\]
Thus $E_1=\ker p$. Since $p(TV)=0$, where $T=L(-1)$, skew symmetry
gives $p(a_m b)=(-1)^{m+1}p(b_m a)$. In particular, if $a\in E_r$,
$b\in E_s$ and $p(a_m b)\ne0$, then
\[
  m+1\geq\max\{r,s\},\qquad \frac r2+\frac s2-m-1\leq0.
\]
This suggests assigning degree $r/2$ to $a$ regarded as an element
of $E_r$. With this choice, a product $a_m b$ of positive degree
is annihilated by $p$.

We define $\G_p^dV$ to be the span of the vectors
\[
  a^1_{m_1}\cdots a^k_{m_k}\vac,\qquad
  a^j\in E_{r_j},\quad m_j\in\Z,\quad
  \sum_{j=1}^k(r_j/2-m_j-1)\geq d,
\]
where the empty product has degree zero. To extend the preceding
inequality to these vectors, we consider the functions
\[
  p\bigl(Y(a^1,z_1)\cdots Y(a^k,z_k)\vac\bigr).
\]
We show in Lemma~\ref{many} that a nonzero homogeneous component of
total degree $-D$ can occur only if $2D\geq\sum_j r_j$. It follows
that $p(\G_p^dV)=0$ for $d>0$. Conversely, every $a\in\ker p$
belongs to $\G_p^{1/2}V$ since $a=a_{-1}\vac$. Thus
\[
  \G_p^{1/2}V=\ker p,\qquad V/\G_p^{1/2}V\simeq\C
\]
with the isomorphism induced by $p$.

We obtain the following theorem in Section~\ref{point}. It does
not require the simplicity of $V$.

\begin{mainthm}\label{pointmain}
Let $V$ be a finitely strongly generated vertex operator algebra of
CFT type and let $p\in X_V$. There is a canonical decreasing
$\frac12\Z$-indexed filtration $\G_p$ of $V$ such that
$\A_p=\gr_{\G_p}V$ is a simple M\"obius vertex algebra with
$\A_p(0)=\C\vac$ and finite-dimensional homogeneous subspaces.
For $n\geq1$ the pairing $(a,b)\mapsto p(a_{n-1}b)$ has finite
rank $\rho_n(p)$, and
\begin{equation}\label{introductionrank}
  \sum_{d\in\frac12\N}(\dim\A_p(d))q^{2d}
     =1+\frac{1-q}{1+q}\sum_{n\geq1}\rho_n(p)q^n.
\end{equation}
If $V$ is simple, then $\G_p$ is separated.
\end{mainthm}

In particular, the Poisson pairing $(f,g)\mapsto p(\{f,g\})$ on
$R(V)$ has rank $\rho_1(p)=\dim\A_p(1/2)$.

We now return to the construction of the lift $\psi_s$ in
\eqref{eq:formal-lifting}. We seek a vector $e=\omega+Tb$ such
that $p(e_jV)=0$ for $-1\leq j\leq2$. Then $e_0=T$, and $e_1$
splits the filtration $\G_p$ on each finite quotient compatibly
with the mode products. Although $e_1$ need not agree with $L(0)$,
in Zhu's exponential coordinate the same kernel defines the Zhu
relations for both gradings. By recording the difference of the
two weights in the powers of $s$, we can therefore apply the
preceding scaling argument to $\A_p$. Since its grading may be
half-integral, we use the Ramond Zhu algebra of $\A_p$. Zhu's
trace recursion shows that the vacuum class is nonzero, so that
we can choose the functional $\ell$ as above.

To find $b$, it suffices by Lemma~\ref{correction} to show that
$\A_p$ contains neither a nonzero quasi-primary vector $x$ of
weight $1$ with $x_0=0$ nor one of weight $3/2$ with $x_0=x_1=0$.
We rule out both possibilities by comparing characters. For a
graded vector space $B=\bigoplus_d B(d)$, put
\[
  H_B(t)=\sum_d\e^{-td}\dim B(d),\qquad
  G_B=\limsup_{t\downarrow0}t\log H_B(t)
\]
whenever the series converges for $t>0$. We take $V(d)=V_d$.

It is here that we use the algebraicity of $[\omega]$. By Zhu's
recursion, a polynomial relation for $[\omega]$ gives a common
differential system for the one-point traces, up to exponentially
small errors after normalization. We use this system to estimate
$H_V(t)$ and compare it with $H_{\A_\varepsilon}(t)$ at the origin.
We obtain
\[
  c\,\e^{G_V/t}\leq H_{\A_\varepsilon}(t)
    \leq H_{\A_p}(t)\leq \e^{G_V/t}\qquad(0<t\leq1)
\]
for some $c>0$. The middle inequality follows from
\eqref{introductionrank} since $\rho_n(p)\geq\rho_n(\varepsilon)$.
The upper bound follows from Theorem~\ref{comparison} and
Lemma~\ref{twotest}. Either of the above vectors would contribute
an oscillator factor forcing $\e^{-G_V/t}H_{\A_p}(t)$ to tend
to zero as $t\downarrow0$, a contradiction.

Thus we can construct $\psi_s$ at every $p\in X_V$, proving
\eqref{pointgoal}. Moreover, $p(\omega)=p(e)=0$ and
$p(L(0)a)-p(b_0a)=p(e_1a)=0$ for all $a\in V$. Theorem~\ref{main}
now follows from the Nullstellensatz.

When $V$ is rational, we also show that the generating functions
formed from the dimensions of $A_n(V)$ and $A_{n,m}(V)$ in
Proposition~\ref{higherresult} have the same exponential growth
rate as $H_V(t)$.

\pdfbookmark[2]{Organization of the paper}{paper-organization}
The paper is organized as follows. In Section~\ref{prelim} we
recall Zhu's algebra, the Ramond Zhu quotient and the exponential
change of coordinates. We construct $\A_p$ and prove
Theorem~\ref{pointmain} in Section~\ref{point}. In
Section~\ref{split} we study the lifting of $p$ and the choice
of the vector $e$. In Section~\ref{trace} we derive the trace
estimates and the common differential system. In
Section~\ref{compare} we compare the characters of $V$ and $\A_p$.
In Section~\ref{removal} we exclude the oscillator factors and
complete the proof of Theorem~\ref{main}. Finally, in
Section~\ref{higher} we estimate the dimensions of the associative
algebras $A_n(V)$ and the bimodules $A_{n,m}(V)$ when $V$ is
rational.

\section{Preliminaries}\label{prelim}

We recall some basic facts about vertex operator algebras and
Zhu's algebra. We also discuss the change of variables used in
Sections~\ref{split} and~\ref{trace}.

\subsection{Zhu's algebra and strong generation}

Throughout the paper we work over $\C$ and put $\N=\Z_{\geq0}$. We follow the notation of \cite{FHL,Z}.
Let $(V,Y,\vac,\cfv)$ be a vertex operator algebra. Write
\[
  Y(a, z) = \sum_{n \in \Z}a_n z^{-n-1}, \qquad
    Y(\cfv, z) = \sum_{n \in \Z}L(n)z^{-n-2}.
\]
Set $T=L(-1)$ and $H=L(0)$. Throughout the paper we assume that $V$ is of
CFT type, that is, $V=\bigoplus_{n\geq 0}V_n$ and $V_0=\C\vac$. We do not
assume that $L(1)V_1=0$.

Recall that an \emph{admissible} $V$-module is a weak $V$-module
$M=\bigoplus_{n\geq 0}M(n)$ such that
\[
 a_jM(n)\subset M(n+\wt a-j-1)
\]
for homogeneous $a\in V$ and $j\in\Z$, where $M(k)=0$ if $k<0$. For any
weak $V$-module $M$ let
\[
 \Omega(M)=\{w\in M\mid a_jw=0\text{ for all homogeneous }a\in V
       \text{ and }j\geq\wt a\}.
\]
For homogeneous $a\in V$, set $o(a)=a_{\wt a-1}$ and extend $o$ linearly to
$V$. If $M$ is an ordinary $V$-module, its contragredient module $M'$ is
the restricted dual of $M$. The vertex operators on $M'$ are defined by \cite{FHL}
\begin{equation}\label{opp}
  \langle Y_{M'}(a, z)f, w\rangle
    = \langle f, Y_M(\e^{zL(1)}(-z^{-2})^{L(0)}a, z^{-1})w\rangle.
\end{equation}

Recall from \cite{Z} that, for $a \in V_r, \ b \in V$,
\[
  a*b = \Res_z\frac{(1+z)^r}{z}Y(a, z)b, \qquad
    a\circ b = \Res_z\frac{(1+z)^r}{z^2}Y(a, z)b.
\]
Extend both products linearly in $a$ and let $O(V)$ be the span of all
$a\circ b$ with $a,b\in V$. Then $A(V)=V/O(V)$ is an associative algebra
with multiplication induced by $*$. Write $\bar a=a+C_2(V)$ and $[a]=a+O(V)$.
The product and the Poisson bracket on $R(V)$ are given by
\[
 \bar a\bar b=\overline{a_{-1}b},\qquad
 \{\bar a,\bar b\}=\overline{a_0b}.
\]
We identify the projection onto $V_0$ with the linear functional
$\varepsilon$ on $V$ such that $\varepsilon(\vac)=1$ and
$\varepsilon(V_n)=0$ for $n>0$.

A subset $S$ of homogeneous vectors of positive weight \emph{strongly
generates} $V$ if $V$ is spanned by
\begin{equation}\label{strong}
  a^1_{-1-j_1}\cdots a^l_{-1-j_l}\vac, \qquad
    a^i \in S, \quad j_i \geq 0, \quad l \geq 0.
\end{equation}

We shall use the fact that $S$ strongly generates $V$ whenever its image
generates $R(V)$. Indeed, the associated graded algebra for Li's decreasing
filtration is generated as a differential algebra by its degree zero
subspace $R(V)$ \cite[Corollary~4.3]{L4}. Products of the divided derivatives
of the $\bar a$, $a\in S$, lift to the words \eqref{strong}. In weight
$h$ the Li filtration vanishes above degree $h$, since each derivative
contributes one to the weight. Successively subtracting such lifts proves
the assertion, also for a nonnegatively half-integrally graded vertex algebra
with degree zero space $\C\vac$.

\subsection{The Ramond Zhu quotient}
We will also consider a vertex algebra $W$ with a semisimple operator $H$
satisfying
\begin{equation}\label{ham}
 [H,a_m]=(Ha)_m-(m+1)a_m.
\end{equation}
We assume that $W$ is purely even, $W=\bigoplus_{d\in\frac12\N}W(d)$,
$W(0)=\C\vac$ and $\dim W(d)<\infty$. Any $e\in W(2)$ satisfying $e_0=T$
and $e_1=H$ is a Virasoro vector. Indeed, $e_3e$ is a scalar multiple of
$\vac$, $e_je=0$ for $j\geq4$ and $e_2e=0$ by skew symmetry.
More explicitly, $2e_2e=Te_3e=0$. Together with $e_0e=Te$, $e_1e=2e$
and $e_3e=(c/2)\vac$, this gives the Virasoro relations for $L_e(n)=e_{n+1}$
by the commutator formula. When taking traces on $W$ itself, we set
$o(a)=0$ if $a$ has nonintegral weight.

For $a\in W(d)$ and $b\in W$ we use the same formulas for $a*b$
and $a\circ b$ as above, with $r=d$. The quotient by the span of
the circle products is the level-zero Ramond Zhu algebra
\cite[Definition~2.8 and Example~2.15]{DSK}, \cite[Definition~2.1]{vE}.
Only its vector space structure will be used for $W=\A_p$.

\begin{remark}[The grading twist and super Zhu algebras]\label{ramondconvention}
The Ramond twist is the grading automorphism $\theta=\e^{2\pi\iu H}$.
For $a\in W(d)$, the modes of the twisted vertex operator have indices
in $d+\Z$. Thus the degree-zero mode $a_{d-1}$ is defined for every $d$.
Since $W$ is purely even, its parity automorphism is the identity even
when $\theta\ne1$. For the superalgebra convention involving the
parity automorphism $\sigma$, see Dong--Zhao
\cite[Definition~2.1 and Section~3]{DZhao}. Here $a_0$ always denotes the
coefficient of $z^{-1}$ in $Y(a,z)$, whereas $o(a)$ acts on each weight
space of $W$.
\end{remark}

\subsection{The exponential coordinate}\leavevmode

We use Huang's change of coordinate \cite[Proposition~6.3]{H1}, with
$\e^z-1$ in place of $\e^{2\pi\iu z}-1$. For the kernels see also
\cite[Proposition~3.12]{vEH} and \cite[Fact~1.15]{SaY}. Put
\[
 f(z)=\frac{\e^z}{\e^z-1},\qquad
 g(z)=-f'(z)=\frac{\e^z}{(\e^z-1)^2},
\]
\begin{equation}\label{kernels}
 a\star b=\Res_z f(z)Y(a,z)b,\qquad
 \Op(W)=\Span\{\Res_z g(z)Y(a,z)b\mid a,b\in W\}.
\end{equation}
Neither expression involves a choice of grading. This fact will be used
in Section~\ref{split}.

\begin{lemma}\label{coord}
For $W$ and $e$ as above there is an invertible linear map $U$ with
$Ua-a$ of lower weight for $a$ homogeneous, $U\vac=\vac$,
$Ue=e-(c/24)\vac$, and
\begin{equation}\label{coordeq}
 UY(a,z)b=Y[Ua,z]Ub,\qquad Y[a,z]=Y(\e^{zH}a,\e^z-1).
\end{equation}
It sends $\Op(W)$ onto the span of the circle products and satisfies
$U(a\star b)=(Ua)*(Ub)$, where for $a\in W(d)$
\[
 a\circ b=\Res_x\frac{(1+x)^d}{x^2}Y(a,x)b,\qquad
 a*b=\Res_x\frac{(1+x)^d}{x}Y(a,x)b.
\]
\end{lemma}

\begin{proof}
Choose $U=\cdots\exp(c_2L_e(2))\exp(c_1L_e(1))$ so that $UTU^{-1}=T+H$.
To see that this is possible, conjugate $T$ successively by the factors,
starting on the right. Since $[L_e(j),T]=(j+1)L_e(j-1)$, the $j$-th
conjugation adds $(j+1)c_jL_e(j-1)$ in degree $1-j$ and changes only terms
of lower degree otherwise. All commutators involved are multiples of
Virasoro operators, with no central term. We can therefore choose the $c_j$
successively. The coefficients of $H$ and $L_e(1)$ are $2c_1$ and
$c_1^2+3c_2$, respectively. This gives $c_1=1/2$ and $c_2=-1/12$.
Since $L_e(1)e=0$ and $L_e(2)e=(c/2)\vac$, we obtain $Ue=e-(c/24)\vac$.
On each vector only finitely many factors act nontrivially.

For $j>0$ we have
\[
 [L_e(j),Y(a,z)]=\sum_{i=0}^{j+1}\binom{j+1}{i}z^{j+1-i}Y(L_e(i-1)a,z).
\]
Consequently $UY(a,z)U^{-1}=Y(B(z)a,z)$, where $B(0)=U$. Indeed each
commutator replaces the field by a finite sum of fields times powers
of $z$. For total index $k$ of the operators $L_e(j)$ a term $z^mY(a',z)$
has $\wt a'=\wt a+m-k$. Thus $k\leq\wt a+m$ for a fixed power in $B(z)a$.
After application to a homogeneous $b$, the coefficient of $z^n$ in this
term has weight $\wt a+\wt b+n-k$, which also bounds $k$ for fixed $n$.
This justifies both expansions. Apply both sides to $\vac$ to obtain
\[
 \e^{zT}B(z)=U\e^{zT}=\e^{z(T+H)}U=\e^{(\e^z-1)T}\e^{zH}U.
\]
The last equality follows by differentiation. We obtain
\[
 B(z)=\e^{(\e^z-1-z)T}\e^{zH}U.
\]
Now $Y(Ta,z)=\partial_zY(a,z)$ gives \eqref{coordeq} by Taylor expansion.
Since $\e^z-1-z\in z^2\C\dbrack{z}$, only finitely many derivatives
contribute to each coefficient after application to a fixed vector.
Finally $x=\e^z-1$ gives $f(z)\,dz=dx/x$ and $g(z)\,dz=dx/x^2$, as required.
\end{proof}

In particular $U$ identifies $V/\Op(V)$ with $A(V)$ as filtered vector
spaces. We record also the following form of the Jacobi identity for use
in Sections~\ref{trace} and~\ref{removal}. For $a,b,v\in W$ take $m\in\N$
such that $a_{m+j}v=0$ for $j\geq0$. Then for $s,n\in\Z$,
\begin{equation}\label{iterate}
 \sum_{i=0}^m\binom mi(a_{s+i}b)_{m+n-i}v
  =\sum_{j\geq0}(-1)^j\binom sj a_{m+s-j}b_{n+j}v.
\end{equation}
Indeed the other terms on the right of the Jacobi identity involve
$b_{n+s-j}a_{m+j}v$ and hence vanish. The displayed sum is finite by
truncation of $Y(b,z)v$. This formula holds in any vertex algebra.

\section{The vertex algebra at a closed point}\label{point}

In this section we prove Theorem~\ref{pointmain}. Unless otherwise stated,
we assume from now on that $V$ is finitely strongly generated. Fix $p\in X_V$.
Since $p(\vac)=1$, we have $V=\C\vac\oplus\ker p$. We construct a filtration
of $V$ such that $p$ induces the projection of the associated graded vertex
algebra onto its degree-zero subspace.

\subsection{The pairings at \texorpdfstring{$p$}{p}}
For $m\in\Z$, let $B_m(a,b)=p(a_m b)$. Then
\begin{equation}\label{pointrelations}
 pT=0,\qquad B_{-1}(a,b)=p(a)p(b),\qquad B_m=0\quad(m<-1).
\end{equation}
Skew symmetry and translation imply
\begin{equation}\label{skew}
 \begin{gathered}
 B_m(a,b)=(-1)^{m+1}B_m(b,a),\\
 B_m(Ta,b)=-mB_{m-1}(a,b),\qquad B_m(a,Tb)=mB_{m-1}(a,b).
 \end{gathered}
\end{equation}
If $a\in\ker p$, then $p(Y(a,z)b)$ contains only negative powers of $z$
for every $b\in V$. We obtain a decreasing sequence of subspaces of
$\ker p$ by requiring the coefficients of $z^{-1},\ldots,z^{-(i-1)}$ to
vanish for all $b$. More precisely, for $i\geq1$, let
\[
 E_i=\{a\in V\mid B_m(a,V)=0\text{ for }m+1<i\}.
\]
Then $E_1=\ker p$ and $TE_i\subset E_{i+1}$. Also,
\begin{equation}\label{ekernel}
 E_{i+1}=E_1\cap\ker B_{i-1},\qquad
 a\in E_i\iff Ta\in E_{i+1}\quad(a\in E_1),
\end{equation}
where $\ker B_{i-1}=\{a\in V\mid B_{i-1}(a,V)=0\}$. Indeed, if
$B_{i-1}(a,V)=0$, applying \eqref{skew} to $B_{i-1}(a,T^jb)$ for
$0\leq j<i$ gives $B_m(a,V)=0$ for $0\leq m<i$.
The second assertion follows by translating the first argument.

\subsection{The filtration at \texorpdfstring{$p$}{p} and its compatibility with products}
Suppose $a\in E_r$, $b\in E_s$ and $p(a_m b)\ne0$. By symmetry,
$m+1\geq\max(r,s)$, so in particular
\[
 r/2+s/2-m-1\leq0.
\]
This inequality suggests the following definition of $\G_p$. Assign degree
zero to $\vac$ and degree $r/2$ to a vector $a$ regarded as an element of
$E_r$. A vector belonging to several $E_r$ may thus be assigned different
degrees.

For $s\in\frac12\Z$ let $\G^sV=\G_p^sV$ be the span of the words
\[
 a^1_{m_1}\cdots a^k_{m_k}\vac,\qquad a^j\in E_{r_j},\quad r_j\geq1,
 \quad m_j\in\Z,\qquad \sum_{j=1}^k(r_j/2-m_j-1)\geq s.
\]
The empty product is $\vac$. Thus $\G^sV=V$ for $s\leq0$.

\begin{lemma}\label{compat}
The filtration is compatible with the vertex algebra structure. More precisely,
\begin{equation}\label{productG}
 T\G^s V\subset\G^{s+1}V,\qquad
 (\G^sV)_m\G^tV\subset\G^{s+t-m-1}V.
\end{equation}
\end{lemma}

\begin{proof}
The first inclusion follows from $[T,a_m]=-ma_{m-1}$. For the second, induct
on the length of the first word. For a first word $a_k u$ use
\[
 (a_k u)_m v=\sum_{j\geq0}(-1)^j\binom kj
   \bigl(a_{k-j}u_{m+j}v-(-1)^ku_{k+m-j}a_jv\bigr).
\]
Both sums truncate on $v$. In the first term apply induction to $u_{m+j}v$
and then apply $a_{k-j}$. In the second, $a_jv$ is already a word of the
prescribed degree, so we can apply induction with $u$ as the first word.
The two indices add to $k+m$ in either order, proving \eqref{productG}.
\end{proof}

In particular, allowing arbitrary parenthesizations in the definition
would give the same filtration.

We next show that $p$ vanishes on $\G^sV$ for $s>0$. The preceding inequality
applies to a product of two vectors. In an iterated product, however, the
assigned degree of an intermediate term does not determine the space $E_r$
to which it belongs. We therefore consider all the vectors in the product
simultaneously. The equality case of the following lemma will also give
the M\"obius action on $\A_p$.

\begin{lemma}\label{many}
Let $a^j\in E_{r_j}$, $r_j\geq1$, $1\leq j\leq k$. Every nonzero homogeneous
component of degree $-D$ of
\[
 f(z_1,\ldots,z_k)=p\bigl(Y(a^1,z_1)\cdots Y(a^k,z_k)\vac\bigr)
\]
satisfies $2D\geq\sum_j r_j$. In case of equality the corresponding component
$f_{-D}$ satisfies
\begin{equation}\label{ward0}
 \sum_j(z_j^2\partial_{z_j}+r_jz_j)f_{-D}=0.
\end{equation}
\end{lemma}

\begin{proof}
Choose symmetric locality exponents $N_{ij}$ for the pairs of fields. Set
$\Delta=\prod_{i<j}(z_i-z_j)^{N_{ij}}$ and $e_i=\sum_{j\ne i}N_{ij}$.
By locality we may permute the fields in $\Delta f$. Placing the $i$-th
field last shows that only nonnegative powers of $z_i$ occur. Placing it
first shows that the degree in $z_i$ is at most $e_i-r_i$. Thus $\Delta f$
is a polynomial even though $p$ need not belong to the restricted dual of
$V$. By \eqref{pointrelations}, this polynomial is invariant under
simultaneous translations.

Take the component $P$ of degree $\deg\Delta-D$ in this polynomial.
By lower truncation $f$ belongs to $\C((z_1))\cdots((z_k))$. In this field
$f_{-D}=\Delta^{-1}P$, where $(z_i-z_j)^{-1}$ is expanded in powers of
$z_j/z_i$ for $i<j$. Every term in this expansion has the indicated total
degree. This justifies taking components without interchanging any infinite
sums in the full dual.

Suppose $P\ne0$ and set $d_i=\deg_{z_i}P$. On the space of polynomials
of separate degrees at most $d_i$ consider the operators
\[
 \sum_i\partial_{z_i},\qquad \sum_i(2z_i\partial_{z_i}-d_i),\qquad
 \sum_i(-z_i^2\partial_{z_i}+d_i z_i).
\]
They give a finite-dimensional representation of $\mathfrak{sl}_2$.
As $\sum_i\partial_{z_i}P=0$, $P$ is a lowest weight vector.
Thus $2\deg P\leq\sum_i d_i$. Since $P=\Delta f_{-D}$, we obtain
\[
 2(\deg\Delta-D)\leq\sum_i d_i\leq2\deg\Delta-\sum_i r_i.
\]
If equality holds, $d_i=e_i-r_i$ for all $i$, and the raising operator also
annihilates $P$. As $\sum_i z_i^2\partial_{z_i}\Delta=(\sum_i e_i z_i)\Delta$,
we get \eqref{ward0}.
\end{proof}

\begin{lemma}\label{properG}
We have $p(\G^sV)=0$ for $s>0$. Moreover, $\G^{1/2}V=E_1$, and the
spaces $\G^sV$ and $E_i$ have finite codimension in $V$.
\end{lemma}

\begin{proof}
The $p$-value of the defining word is the coefficient of
$\prod_jz_j^{-m_j-1}$ in $f$. For this coefficient $D=\sum_j(m_j+1)$.
If the word has positive degree, then $2D<\sum_j r_j$, so the coefficient
vanishes by Lemma~\ref{many}. Conversely $a=a_{-1}\vac\in\G^{1/2}V$ for
$a\in E_1$. Finally replace each strong generator $a$ by
$a-p(a)\vac$. The negative modes of these vectors on $\vac$ still span
$V$, as only the $(-1)$-mode changes, by a scalar operator. A word in
modes $-1-j_i$ has degree at least $\sum_i(1/2+j_i)$, so only finitely
many such words are needed modulo $\G^sV$. If $s>i-1$, \eqref{productG}
gives $p((\G^sV)_m V)=0$ for $m+1<i$. Hence $\G^sV\subset E_i$, as required.
\end{proof}

\subsection{The M\"obius structure on \texorpdfstring{$\A_p$}{the graded algebra}}
By \eqref{skew}, $TE_i\subset E_{i+1}$, whereas $T$ raises the filtration
degree in $\G$ by one. We compare the two filtrations by considering
successive translates of vectors in $E_i$. For $i\geq1$, choose a subspace
$U_i$ of $E_i$ complementary to the radical of $B_{i-1}|_{E_i\times E_i}$.
Then $U_i$ is finite dimensional by Lemma~\ref{properG}, and $B_{i-1}$ is
nondegenerate on $U_i$.

Put $\A_p=\bigoplus_{h\in\frac12\N}\G^hV/\G^{h+1/2}V$. By
\eqref{productG} the vacuum, translation and the products $a_m b$ induce
those of a graded vertex algebra on $\A_p$. Indeed each term in the mode
Jacobi identity has the same degree shift, and the grading gives lower
truncation. The projection $\epsilon_p$ onto $\A_p(0)=\C\vac$ is induced
by $p$.

For $i\geq1$ there is a natural map
\[
 E_i\longrightarrow\A_p(i/2),\qquad a\longmapsto\sigma_i(a).
\]
The inclusion $TE_{i-1}\subset E_i$ for $i\geq2$ accounts for part of the
kernel. Indeed $TE_{i-1}$ has filtration degree at least $(i+1)/2$.

\begin{lemma}\label{orthog}
For $d\geq1$ we have
\begin{align}
 E_d&=E_{d+1}+\sum_{i=1}^d T^{d-i}U_i,\label{strings}\\
 \ker\sigma_d={}\rad(B_{d-1}|_{E_d\times E_d})&=E_{d+1}+TE_{d-1},\label{radE}
\end{align}
where the sum in \eqref{strings} is direct modulo $E_{d+1}$ and the last
term of \eqref{radE} is omitted for $d=1$. Moreover, for $0<s\leq N/2$,
\begin{equation}\label{filtration}
 \G^sV=E_N+\sum_{\substack{i\geq1,\ j\geq0,\ i+j<N\\ i/2+j\geq s}}T^jU_i.
\end{equation}
\end{lemma}

\begin{proof}

We first prove \eqref{radE}, using $i$ in place of $d$. The right hand side
is contained in $\ker\sigma_i$, since $E_j\subset\G^{j/2}V$ and $T$ raises
degree by one. If $\sigma_i(a)=0$, then $a_{i-1}E_i\subset\G^{1/2}V$ by
\eqref{productG}, so $a$ is in the radical. For $i=1$ equality follows
from \eqref{ekernel} and $B_0(a,\vac)=0$.

Let $i\geq2$ and denote the radical by $R_i$. For $a\in R_i$ the functional
$B_{i-1}(a,-)$ vanishes on $E_i$ and on $TE_1$, the latter by \eqref{skew}
and $a\in E_i$. It also vanishes on $\vac$. Hence \eqref{ekernel} gives an
injection
\[
 R_i/E_{i+1}\longrightarrow\bigl(E_1/(E_i+TE_1)\bigr)^*.
\]
By \eqref{ekernel}, $T$ induces an injection $E_1/E_{i-1}\to E_1/E_i$.
Consequently the space on the right has dimension
\[
 \dim(E_1/E_i)-\dim(E_1/E_{i-1})=\dim(E_{i-1}/E_i).
\]
Again by \eqref{ekernel}, this is exactly the dimension of the image of
$TE_{i-1}$ modulo $E_{i+1}$. This proves \eqref{radE}.

Thus $E_i/E_{i+1}$ is the direct sum of the image of $U_i$ and the image
of $E_{i-1}/E_i$ under $T$, the second summand being omitted for $i=1$.
Iteration proves \eqref{strings}.

By \eqref{skew},
\begin{equation}\label{triangular}
 B_{d-1}(T^{d-i}u_i,v)=(-1)^{d-i}\frac{(d-1)!}{(i-1)!}B_{i-1}(u_i,v).
\end{equation}
To prove \eqref{filtration}, observe that each summand on the right has
the required degree. Conversely, expand a vector of $\G^sV$ modulo $E_N$
by \eqref{strings}. Its vacuum coefficient vanishes by
Lemma~\ref{properG}. If a term $T^ju_i$ of least degree $h = i/2+j$ has $h
< s$, choose $v \in U_i$ with $B_{i-1}(u_i, v) \ne 0$. Then $B_{i+j-1}(-,
v)$ kills $\G^sV$, since the product has degree at least $s-h > 0$. It
also kills $E_N$ since $i+j < N$. By \eqref{skew}, it can be nonzero on
$T^{j'}U_{i'}$ only if
\[
  i+j \geq \max(i, i')+j'
    = i/2+(i'/2+j')+|i-i'|/2.
\]
As $i'/2+j' \geq h$, this forces $i' = i$ and $j' = j$. The functional
thus singles out $T^ju_i$, on which it is nonzero by \eqref{triangular}.
This is a contradiction.
\end{proof}

We use the same letter for a vector of $U_i$ and its image in
$\A_p(i/2)$. By \eqref{radE}, this image of $U_i$ is $\sigma_i(E_i)$
and is independent of the complement.

\begin{theorem}\label{tangent}
The vertex algebra $\A_p$ is simple. Its homogeneous subspaces are finite
dimensional and
\begin{equation}\label{decomp}
  \A_p = \C\vac\oplus\bigoplus_{i \geq 1, \ j \geq 0}T^jU_i, \qquad
    H_p T^ju = (i/2+j)T^ju \quad (u \in U_i).
\end{equation}
The operators $T, H_p, L_p(1)$ give a M\"obius structure, where
$L_p(1)\vac = 0$ and
\[
  L_p(1) T^ju = j(i+j-1)T^{j-1}u \qquad (u \in U_i),
\]
with value zero for $j = 0$. If $V$ is simple, the filtration $\G$ is separated.
\end{theorem}

\begin{proof}
By \eqref{productG} the vertex algebra identities pass to the associated
graded, where the nonnegative grading ensures truncation. The
decomposition \eqref{decomp} follows from Lemma~\ref{orthog}. Indeed,
taking $N>2h$ in \eqref{filtration}, the terms of degree $h$ span
$\A_p(h)$ and the tests in \eqref{triangular} separate their coefficients. Since the
intersection of the $\G^sV$ is an ideal by \eqref{productG} and does not
contain $\vac$, the filtration is separated when $V$ is simple.

Let $\epsilon_p$ denote the projection of $\A_p$ onto $\C\vac$, identified
with $\C$. By the proof of Lemma~\ref{orthog}, for any nonzero homogeneous
$a$ of weight $h>0$ there exist $i$ and $v\in U_i$ such that
$\epsilon_p(a_{h+i/2-1}v)\ne0$. By skew symmetry, $v_{h+i/2-1}a$ is a
nonzero multiple of $\vac$. If $a$ is the component of largest weight of
a vector in $\A_p$, then $v_{h+i/2-1}$ annihilates all its components of
smaller weight. Thus every nonzero submodule of $\A_p$ contains
$\vac$, proving that $\A_p$ is simple.

The $\mathfrak{sl}_2$ relations follow directly from the formulas for the
action of $T,H_p$ and $L_p(1)$ on $T^ju$ with $u\in U_i$ and on $\vac$.
For covariance, take $a^j \in U_{r_j}$. A product of these insertions
contributes to the vacuum coefficient in $\A_p$ only if $D = \sum_j
r_j/2$, in which case the projection to degree zero is $p$. If an intermediate symbol vanishes,
\eqref{productG} places the final word in $\G^{1/2}V$, so this identification
still holds. The
coefficient therefore vanishes if this sum is nonintegral, and otherwise
satisfies \eqref{ward0} by the equality case of Lemma~\ref{many}.
Differentiating in the insertion variables extends the identity to
translates, since
\[
  \partial_z^j(z^2\partial_z+r_i z)
    = \bigl(z^2\partial_z+(r_i+2j)z\bigr)\partial_z^j
    +j(r_i+j-1)\partial_z^{j-1}
    \qquad (j \geq 1).
\]
The last coefficient is exactly the one in the formula for $L_p(1)T^j$.

To recover the field identity from these vacuum coefficients, set
\[
  \mathcal{D}_z(a) = Y(L_p(1)a, z)+2zY(H_pa, z)+z^2\partial_zY(a, z).
\]
By creation we may set the last variable equal to zero. For two
and three insertions we get
\begin{align*}
 0&=\epsilon_p\bigl(\mathcal D_x(v)u+Y(v,x)L_p(1)u\bigr),\\
 0&=\epsilon_p\bigl(\mathcal D_x(v)Y(a,z)b+Y(v,x)\mathcal D_z(a)b\\
 &\hspace{47mm}{}+Y(v,x)Y(a,z)L_p(1)b\bigr).
\end{align*}
Take $u=Y(a,z)b$ coefficientwise in the first identity and subtract the
second. Then
\[
 \epsilon_p Y(v,x)\bigl([L_p(1),Y(a,z)]-\mathcal D_z(a)\bigr)b=0.
\]
Since the vacuum matrix coefficients separate the vectors of $\A_p$, this
proves the M\"obius covariance identity.
\end{proof}

In particular $\A_p(1/2)=\sigma_1(E_1)$ and $\ker\sigma_1=E_2$.
If $x=\sigma_1(a)$ and $y=\sigma_1(b)$ with $a,b\in E_1$, then
\[
 x_0y=p(a_0b)\vac,\qquad [x_m,y_n]=p(a_0b)\delta_{m+n,-1}\Id,
\]
since $x_jy=0$ for $j\geq1$ by weight. By Lemma~\ref{orthog} the
alternating form so obtained on $\A_p(1/2)$ is nondegenerate. Thus
$\dim\A_p(1/2)$ is even and equals the rank of the Poisson pairing at $p$.

\subsection{Ranks and graded dimensions}

Although the choice of $U_i$ is not unique, its dimension is determined by
the ranks of the bilinear forms $B_m$. We now compute the graded dimension
of $\A_p$.

\begin{corollary}\label{ranks}
Put $u_i = \dim U_i$, $\rho_n(p) = \rk B_{n-1}$, and $s_n(p) = \sum_{0 < h
\leq n/2}\dim\A_p(h)$, with $s_0(p) = 0$. For $n \geq 1$ we have
\begin{equation}\label{ranks2}
  \rho_n(p) = \sum_{i = 1}^n(n-i+1)u_i = s_n(p)+s_{n-1}(p)
    \geq \rho_n(\varepsilon).
\end{equation}
Consequently, for $q = \e^{-t/2}$,
\begin{equation}\label{ranktransform}
  H_{\A_p}(t)-1 = \frac{\sum_{i \geq 1}u_i q^i}{1-q^2}
    = \frac{1-q}{1+q}\sum_{n \geq 1}\rho_n(p)q^n.
\end{equation}
The series identity holds formally and at every point of convergence.
\end{corollary}

\begin{proof}
Since $\vac$ lies in the kernel of $B_{n-1}$, we have
$\rk B_{n-1}=\dim(E_1/E_{n+1})$. By \eqref{strings}, a basis vector of $U_i$
with $i\leq n$ contributes $n-i+1$ translates to this quotient. By
\eqref{decomp}, the translates of the same basis vector contribute one
term at each power $q^i,q^{i+2},\ldots$ in the graded dimension. The total
contribution to $s_n(p)+s_{n-1}(p)$ is therefore $n-i+1$. This proves the
two equalities in \eqref{ranks2}. Summing over $n$ gives \eqref{ranktransform}.

For homogeneous $a\in V$ set $p_z(a)=z^{\wt a}p(a)$ and extend $p_z$
linearly to $V$. Then $p_z\in X_V$ and $p_0=\varepsilon$. For $z\ne 0$ we
have
\[
 p_z(a_{n-1}b)=z^{-n}p\big((z^Ha)_{n-1}z^Hb\big).
\]
Thus $\rho_n(p_z)=\rho_n(p)$ for $z\ne 0$. Since every finite minor of the
pairing is a polynomial in $z$, we have
$\rho_n(\varepsilon)\leq\rho_n(p)$, as desired.
\end{proof}

Theorem~\ref{tangent} and Corollary~\ref{ranks} prove
Theorem~\ref{pointmain}. Since $(1-q)/(1+q) > 0$ for $0 < q < 1$, the rank
comparison gives
\[
  H_{\A_p}(t) \geq H_{\A_\varepsilon}(t)
\]
whenever both sides converge.

\begin{remark}[The continuous dual]\label{dual}
We will use the following description of the continuous dual of $V$ in
Section~\ref{compare}. Let $W_p$ be the subspace of the full dual of $V$
spanned by the functionals $(a^1_{m_1})^{\mathrm t}\cdots
(a^k_{m_k})^{\mathrm t}p$, where $a^i\in V$, $m_i\in\Z$ and $k\geq0$.
Let $F_bW_p$ be the span of those functionals for which
$\sum_{i=1}^k(m_i+1)\leq b$. Set $\G^{>b}V=\bigcup_{s>b}\G^sV$. Then
\begin{equation}\label{dualbounds}
 F_bW_p\subset(\G^{>b}V)^\perp\subset F_{2b}W_p\qquad(b\geq0).
\end{equation}
The first inclusion follows from \eqref{productG} since $V=\G^0V$.
For $h=i/2+j$ and $v\in U_i$, the functional $(v_{i+j-1})^{\mathrm t}p$
belongs to $F_{2h}W_p$ since $i+j=h+i/2\leq2h$. By \eqref{triangular}
and the proof of \eqref{filtration}, these functionals vanish on
$\G^{>h}V$ and induce a spanning set of the dual of $\A_p(h)$ for $h>0$.
Descending induction on the finitely many degrees at most $b$ gives the
second inclusion. In particular, $p$ and the functionals $(a_m)^{\mathrm t}p$
span the continuous dual.
\end{remark}

\subsection{Two examples}
We illustrate the construction of $\A_p$ with two examples. For a Heisenberg
vertex operator algebra, the isomorphism class of $\A_p$ is independent of
$p$. For the universal Virasoro vertex operator algebra, $\A_p$ is a
Heisenberg vertex algebra of rank one whenever $p\ne\varepsilon$.

\begin{example}[Heisenberg vertex algebras]\label{ex:heisenberg-point}
Let $M_\ell(1)$ be the rank-$\ell$ Heisenberg vertex operator algebra,
with generators $h^1, \ldots, h^\ell$ satisfying
\[
  h^i_1h^j = \delta_{ij}\vac, \qquad h^i_mh^j = 0
    \quad (m \geq 0, \ m \ne 1), \qquad
    \cfv = \frac{1}{2}\sum_{i = 1}^\ell h^i_{-1}h^i.
\]
Its $C_2$-algebra is $\C[\bar{h}^1, \ldots, \bar{h}^\ell]$. For $\lambda =
(\lambda_1, \ldots, \lambda_\ell) \in \C^\ell$, let $p_\lambda(\bar{h}^i)
= \lambda_i$, and put $u^i = h^i-\lambda_i\vac$. Then
\begin{equation}\label{heisenbergG}
  \G^s_{p_\lambda}M_\ell(1) =
    \Span\left\{u^{i_1}_{-n_1}\cdots u^{i_k}_{-n_k}\vac
    \;\middle|\; n_j\geq 1,\quad \sum_j n_j\geq s\right\}.
\end{equation}
Consequently, $\A_{p_\lambda}$ is the usual rank-$\ell$ Heisenberg vertex
algebra, with the images of the $u^i$ in degree one, and
\[
  H_{\A_{p_\lambda}}(t) = H_{M_\ell(1)}(t)
    = \prod_{n \geq 1}(1-\e^{-tn})^{-\ell}.
\]
\end{example}

\begin{example}[A nonzero point of the universal Virasoro algebra]
\label{ex:virasoro-point}
Let $V^c$ be the universal Virasoro vertex operator algebra of central
charge $c$, so that $R(V^c) = \C[\bar{\cfv}]$. The construction of $\A_p$
applies even when $V^c$ is not simple. Fix $\alpha \ne 0$, let
$p_\alpha(\bar{\cfv}) = \alpha$, and write $w = \cfv-\alpha\vac$. Then
$\A_{p_\alpha}$ is a rank-one Heisenberg vertex algebra. More precisely,
its generator $x$, the image of $w$ in degree one, satisfies
\begin{equation}\label{virasoro-point-products}
  x_1x = 2\alpha\vac, \qquad
    x_mx = 0 \quad (m \geq 0, \ m \ne 1).
\end{equation}
This description is independent of $c$.
In particular,
\begin{equation}\label{virchar}
 H_{\A_{p_\alpha}}(t)=\prod_{n\geq1}(1-\e^{-tn})^{-1}
 =\frac{H_{V^c}(t)}{1-\e^{-t}}.
\end{equation}
\end{example}

\begin{proof}[Proof of the two examples]
In either case the generators have a common weight $d$, equal to $1$ or
$2$. Use the PBW basis of ordered monomials in their modes $a_{-n}$,
$n\geq1$, with the $n$'s in decreasing order, allowing repetitions. A
monomial with some $n\geq2$ belongs to $C_2$ since
$(T^{n-2}a)_{-2}=(n-1)!\,a_{-n}$. Conversely, if $v,w$ are PBW monomials
of lengths $k,l$, then $v_{-2}w$ has length at most $k+l$ after expansion.
Indeed the iterate formula expresses a mode of $v$ on $w$ in terms of
products of at most $k$ generator modes, and the commutation relations
do not increase length. Since $\wt(v_{-2}w)\geq d(k+l)+1$ for a nonzero
product, every resulting monomial has some $n\geq2$. This proves both
descriptions of $R(V)$.

In Example~\ref{ex:heisenberg-point} each $u^i$ belongs to $E_2$ since
$h^i_0=0$ on $M_\ell(1)$. In Example~\ref{ex:virasoro-point} put
$u^1=w=\omega-\alpha\vac$. Here $u^1_0=T$, so again $u^1\in E_2$.
In both cases the symbols $x^i=\sigma_2(u^i)$ satisfy
\[
 x^i_1x^j=\gamma\delta_{ij}\vac,\qquad
 x^i_m x^j=0\quad(m\geq0,\ m\ne1),
\]
where $\gamma=1$ or $2\alpha$, respectively. Indeed the product of index
$1$ is $p(u^i_1u^j)\vac$, and $\omega_1\omega=2\omega$. The zeroth mode
of each symbol is zero since $u^i_0$ is zero or raises filtration degree
by one. Higher products vanish by degree.

The commutator formula now gives $[x^i_m,x^j_n]=m\gamma\delta_{ij}
\delta_{m+n,0}\Id$. The ordered monomials in the $x^i_{-n}$ on $\vac$
are independent, since $x^i_n/(n\gamma)$ acts as differentiation with
respect to $x^i_{-n}$ for $n>0$. The corresponding monomials in the
$u^i_{-n}$ form a basis of the original algebra. In fact only the
$(-1)$-modes have changed, by scalars, so the change of basis is triangular
in the length. Their symbols in degree equal to the sum of the $n$'s are
just the independent monomials in the $x^i_{-n}$. Thus the terms of least
degree in any nonzero linear combination give its symbol. This proves
\eqref{heisenbergG} and the asserted isomorphisms after rescaling the
generators. In the Virasoro case the original PBW generators $L(-n-1)$
have weights $n+1$, giving the stated character formula.
\end{proof}

There is a useful description of the change of grading in
Example~\ref{ex:heisenberg-point}. Since $h^i_0=0$, the commutator formula gives
\[
 [h^i_1,Y(a,z)]=Y(h^i_1a,z).
\]
Each $h^i_1$ lowers weight by one. Thus
$\phi_\lambda=\exp(\sum_i\lambda_i h^i_1)$ is a vertex algebra automorphism.
It sends $h^i$ to $h^i+\lambda_i\vac$, so
$p_\lambda=\varepsilon\phi_\lambda$ on the polynomial algebra
above. In particular $\phi_\lambda$ carries $E_j(p_\lambda)$ onto
$E_j(\varepsilon)$ for every $j$. Now $\omega\in E_4(\varepsilon)$ since
$L(1)h^i=0$ and the $h^i$ span the weight one subspace. Hence
\begin{gather*}
 e_\lambda=\phi_\lambda^{-1}\omega
 {}=\frac12\sum_i u^i_{-1}u^i
 =\omega-\sum_i\lambda_i h^i+\frac12\sum_i\lambda_i^2\vac
 \in E_4(p_\lambda),\\
 (e_\lambda)_0=T,\qquad (e_\lambda)_1=H-\sum_i\lambda_i h^i_1.
\end{gather*}
The degree two symbol of $e_\lambda$ is the usual Heisenberg conformal vector.

In Example~\ref{ex:virasoro-point}, the image of
$\omega-\alpha\vac$ has weight one in $\A_{p_\alpha}$, although $\omega$
has weight two in $V^c$. In Section~\ref{removal} we shall see from the
mode relations how a Heisenberg factor affects the normalized character.

\section{Lifting a closed point}\label{split}

Fix $p\in X_V$. To prove \eqref{pointgoal}, let $a\in V_n$ satisfy
$\eta_V(\bar a)=0$. By the definition of $F_nA(V)$, we can write
\[
 a-v=\sum_i a^i\circ b^i,\qquad v\in\bigoplus_{j<n}V_j,
\]
where $a^i$ and $b^i$ are homogeneous of weights $r_i$ and $l_i$,
respectively. Since terms of the same weight on the right may cancel,
some of the $r_i+l_i+1$ may be greater than $n$. We will recover
$p(a)$ directly from $a-v$ by comparing its two gradings in the
exponential coordinate.

\subsection{Splitting the filtration}
Recall that $e\in E_4$ if and only if $p(e_jV)=0$ for $-1\leq j\leq2$.

We first determine the action of the symbol of such a vector if $e_0=T$.
We include the cases $r=2,3$ which we need in order to construct $e$.

\begin{lemma}\label{symbol}
Let $r\in\{2,3,4\}$ and $u\in E_r$ with $u_0=T$. Put $x=\sigma_r(u)$.
On $\A_p$ we have
\[
 \begin{array}{ll}
 x_0=0&\text{if }r=2,\\
 x_0=x_1=0&\text{if }r=3,\\
 x_0=T,\quad x_1=H_p,\quad x_2=L_p(1)&\text{if }r=4.
 \end{array}
\]
In the last case $u_1$ preserves the filtration and induces $H_p$.
\end{lemma}

\begin{proof}
By Theorem~\ref{tangent}, $x\in\sigma_r(E_r)=U_r$ is quasi-primary of
weight $r/2$. The condition $L_p(1)x=0$ is important when $r=3$, since
$L_p(1)Tv=v$ for $v\in\A_p(1/2)$. Taking coefficients in the M\"obius
covariance formula for $x$ gives
\begin{equation}\label{cov}
 [L_p(1),x_m]=(r-m-2)x_{m+1}.
\end{equation}
Indeed the terms $2zY(H_px,z)$ and $z^2\partial_zY(x,z)$ contribute
$rx_{m+1}$ and $-(m+2)x_{m+1}$, respectively.

On $\A_p(s)$ the mode $x_0$ is induced by $u_0$ in degree $s+r/2-1$.
But $u_0\G^sV=T\G^sV\subset\G^{s+1}V$. For $r=2,3$ we have
$s+r/2-1<s+1$, so $x_0=0$. If $r=3$, \eqref{cov} gives $x_1=[L_p(1),x_0]=0$.

For $r=4$ the two degrees agree, so $x_0=T$ on $\A_p$. Applying
\eqref{cov} at $m=0,1$ gives
\[
 2x_1=[L_p(1),T]=2H_p,\qquad x_2=[L_p(1),H_p]=L_p(1).
\]
Since $u\in\G^2V$, \eqref{productG} gives $u_1\G^sV\subset\G^sV$ and the
induced operator is $x_1$.
\end{proof}

Let $e\in E_4$ with $e_0=T$ and set $D=e_1$. Since
$(Ta)_{m+1}=-(m+1)a_m$, the commutator formula gives
\begin{equation}\label{commD}
 [D,a_m]{}=(e_0a)_{m+1}+(e_1a)_m=(Da)_m-(m+1)a_m.
\end{equation}

We do not assume that $e$ is homogeneous for $H$ or that $e_1$ acts
locally finitely on $V$. It suffices to work on finite quotients of
the filtration.

\begin{lemma}\label{splitD}
There are linear maps $\pi_d\colon V\to\A_p(d)$, $d\in\frac12\N$, with
$\pi_0a=p(a)\vac$, such that for every $N\in\frac12\N$
\begin{equation}\label{finite-split}
 V/\G^{N+1/2}V\longrightarrow\bigoplus_{d\leq N}\A_p(d),\qquad
 a+\G^{N+1/2}V\longmapsto(\pi_d a)_{d\leq N}
\end{equation}
is an isomorphism intertwining $e_1$ and $H_p$. Moreover for $a,b\in V$
and $m\in\Z$,
\begin{equation}\label{finite-modes}
 \pi_h(a_m b)=\sum_{d+d'=h+m+1}(\pi_d a)_m(\pi_{d'}b).
\end{equation}
\end{lemma}

\begin{proof}
By Lemma~\ref{symbol}, $(D-d)\G^dV\subset\G^{d+1/2}V$. Thus the product
$\prod_{0\leq d\leq N}(D-d)$, with $d$ running through the half-integers,
kills $V/\G^{N+1/2}V$. The roots are distinct. A nonzero $d$-eigenvector
in this quotient has first nonzero symbol in degree $d$, since $D$ acts
on each graded piece by its degree. Conversely, projecting any lift of
a degree $d$ symbol onto the $d$-eigenspace preserves that symbol.
Indeed the projection is a polynomial in $D$ taking the value one at $d$.
This identifies the eigenspace with $\A_p(d)$. These identifications are
compatible with the natural quotient maps, proving \eqref{finite-split}.

Fix $m,h$ and take $N\geq\max(h,h+m+1)$. By \eqref{productG} the $m$-th
product gives a bilinear map from two copies of $V/\G^{N+1/2}V$ into
$V/\G^{h+1/2}V$. By \eqref{commD} the product of two eigenvectors with
eigenvalues $d,d'$ has eigenvalue $d+d'-m-1$ if nonzero. Its component
of degree $h$ therefore vanishes unless $d+d'=h+m+1$. In case of equality
the product in degree $h$ is the product of the two symbols by the
definition of $\A_p$. This proves \eqref{finite-modes}.
\end{proof}

\subsection{Comparison of the two Zhu quotients}
It suffices to lift a relation in $O(V)$ with prescribed highest weight
term and extract its vacuum coefficient for the grading at $p$. We use a
formal variable $s$ to record the difference of the two weights.

\begin{proposition}\label{symbol-lift}
Suppose that $e\in E_4$ and $e_0=T$. Then $\A_p$ is finitely
strongly generated and the degree two symbol of $e$ is a Virasoro vector
giving its grading. If $\vac\notin\Op(\A_p)$, then $p(\ker\eta_V)=0$.
\end{proposition}

\begin{proof}
The modes with indices $0,1$ of $\sigma_4(e)$ are $T,H_p$ by $e_0=T$
and Lemma~\ref{symbol}. This proves the assertion about the Virasoro vector.

Put $R=R(\A_p)$ and $J=R_{>0}$. Let $\mathfrak m$ be the kernel of $p$ in
$R(V)$. Fix $N\in\frac12\N$. Since $R$ is nonnegatively graded, $R_{>N}$
is an ideal. We have a surjective algebra homomorphism
\[
 R(V)\longrightarrow R/R_{>N},\qquad
 \bar a\longmapsto\sum_{d\leq N}\overline{\pi_d a}+R_{>N}.
\]
Indeed \eqref{finite-modes} with $m=-2$ shows that each component of a
$(-2)$-product belongs to $C_2(\A_p)$, and $m=-1$ gives multiplicativity.
Surjectivity follows from \eqref{finite-split}. The degree zero component
is $p$, so $\mathfrak m$ maps onto $J/R_{>N}$. Passing to the quotients by
the squares gives a surjection
\[
 \mathfrak m/\mathfrak m^2\twoheadrightarrow J/(J^2+R_{>N})
 \simeq\bigoplus_{0<d\leq N}(J/J^2)_d.
\]
If $\bar a^1,\ldots,\bar a^l$ generate $R(V)$, then
$\bar a^i-p(a^i)\bar{\vac}$ generate $\mathfrak m$ as an ideal.
Thus $\dim\mathfrak m/\mathfrak m^2\leq l$. Since the surjection above holds
for every $N$, we obtain $\dim J/J^2\leq\dim\mathfrak m/\mathfrak m^2<\infty$.

Homogeneous lifts of a basis of $J/J^2$ generate $R(\A_p)$ by induction on
weight. They lift to strong generators of $\A_p$ by the argument following
\eqref{strong}.

For $a\in V_n$ introduce the Laurent series
\[
 \theta_s(a)=\sum_{d\geq0}s^{2d-2n}\pi_d a\in\A_p((s))
\]
and extend linearly. The term $-m-1$ cancels when we subtract the two
degrees. Indeed, if $b\in V_l$, the term $(\pi_d a)_m(\pi_{d'} b)$ in
\eqref{finite-modes} occurs with exponent
\[
 2(d+d'-m-1)-2(n+l-m-1)=(2d-2n)+(2d'-2l).
\]
Thus for every $m$
\[
 \theta_s(a_m b)=(\theta_s a)_m(\theta_s b).
\]
Consequently $\theta_s(\Op(V))\subset\Op(\A_p)((s))$. For clarity, write
$\theta_s a=\sum_i a^{(i)}s^i$ and $\theta_s b=\sum_j b^{(j)}s^j$. Then
\[
 [s^k]\theta_s\bigl(\Res_z g(z)Y(a,z)b\bigr)
   =\sum_{i+j=k}\Res_z g(z)Y(a^{(i)},z)b^{(j)}.
\]
Indeed, if $a,b$ have weights at most $N,M$, respectively, then
$i\geq-2N$ and $j\geq-2M$. For fixed $k$ this leaves only finitely many
pairs, independently of the mode index. For each pair, lower truncation
makes the residue a finite sum.

We now use the fact that the kernel $g(z)$ is independent of both gradings.
Let $a\in V_n$ with $\eta_V(\bar a)=0$. Then $a-v\in O(V)$ for some $v$ of
lower weight. By Lemma~\ref{coord}, $U^{-1}(a-v)$ belongs to $\Op(V)$ and
has highest term $a$. Thus
\[
 [s^{-2n}]\theta_s\bigl(U^{-1}(a-v)\bigr)=p(a)\vac\in\Op(\A_p).
\]
No lower weight term contributes to this power of $s$. Thus $p(a)=0$ if
$\vac\notin\Op(\A_p)$. Since $\ker\eta_V$ is homogeneous, the result follows.
\end{proof}

The same computation gives a lift of $p$ to a functional on the deformed
circle products. Suppose $\vac\notin\Op(\A_p)$ and choose a linear
functional $\ell$ on $\A_p/\Op(\A_p)$ with $\ell(\vac)=1$. Regard $\ell$
as a functional on $\A_p$ and put
\[
 \psi_s(a)=s^{2n}\ell\bigl(\theta_s(U^{-1}a)\bigr)\qquad(a\in V_n).
\]
Extend linearly. Since $U^{-1}a-a$ has lower weight, $\psi_s(a)$ belongs
to $\C\dbrack{s}$ and $\psi_0(a)=p(a)$. If $a\in V_n$, $b\in V_l$, then
\[
 \psi_s\left(\Res_z\frac{(1+s^2z)^n}{z^2}Y(a,z)b\right)
  =s^{2(n+l+1)}\ell\bigl(\theta_s(U^{-1}(a\circ b))\bigr)=0.
\]
Indeed, the factor $s^{2j}$ in the term $a_{j-2}b$ compensates for its
drop in weight by $j$.

\subsection{The choice of the vector \texorpdfstring{$e$}{e}}
We give a sufficient condition for the existence of $e\in E_4$ with
$e_0=T$. Since $(Tb)_j=-jb_{j-1}$, we have
\[
 (\omega+Tb)_0=T,\qquad(\omega+Tb)_1=H-b_0.
\]
Thus it suffices to find $b\in V$ such that $\omega+Tb\in E_4$. We will
verify the other hypothesis of Proposition~\ref{symbol-lift}, namely
$\vac\notin\Op(\A_p)$, in Section~\ref{trace}.

An element $e\in E_4$ with $e_0=T$ need not lie in $\omega+TV$.
For example, the vector $e_\lambda$ in Example~\ref{ex:heisenberg-point}
has a nonzero component of weight one if $\lambda\ne0$, whereas $TV$ has
no such component. Recall that a homogeneous vector of positive weight in
$\A_p$ is \emph{quasi-primary} if it is annihilated by $L_p(1)$.

\begin{lemma}\label{correction}
Assume that every quasi-primary vector $x\in\A_p$ satisfying one of the
following conditions is zero.
\begin{enumerate}[label=\textup{(\roman*)}]
\item $x$ has weight $1$ and $x_0=0$ on $\A_p$.
\item $x$ has weight $3/2$ and $x_0=x_1=0$ on $\A_p$.
\end{enumerate}
Then some $e\in\omega+TV$ belongs to $E_4$ and has $e_0=T$.
\end{lemma}

\begin{proof}
Suppose $u\in E_r$ and $u_0=T$, where $r=2$ or $3$. By Lemma~\ref{symbol},
$x=\sigma_r(u)$ is quasi-primary and satisfies (i) or (ii), respectively.
Hence $x=0$. In both cases \eqref{radE} gives
\[
 u\in E_{r+1}+TE_{r-1}.
\]
We may therefore add a translate to put $u$ in $E_{r+1}$ without changing
its zeroth mode.

Start with $w=\omega-p(\omega)\vac$. Then $w\in E_2$ since
$p(w)=0$ and $pw_0=pT=0$. By the case $r=2$, $\sigma_2(w)=0$. Thus
\[
 0=B_1(w,w)=p(Hw)=2p(\omega)
\]
by \eqref{radE}. It follows that $w=\omega$ and $u=\omega+Tb\in E_3$ for
some $b\in E_1$.

Since $pu_1=0$, we have
\[
 p(Ha)=B_0(b,a)=p(b_0a)\qquad(a\in V).
\]
In geometric terms, the Euler vector field agrees at $p$ with a Hamiltonian
vector field. Applying the case $r=3$ to $u$ gives
$e=\omega+T(b+b')\in E_4$ for some $b'\in E_2$, as required.
\end{proof}

The converse need not hold. At the origin of $M_1(1)$ in
Example~\ref{ex:heisenberg-point} we can take $e=\omega$, although the
nonzero generator $x\in\A_\varepsilon(1)$ satisfies $x_0=0$ on
$\A_\varepsilon$.

\section{Trace functions}\label{trace}

Let $W=\bigoplus_{r\in\frac12\N}W(r)$ be a finitely strongly generated
vertex algebra as in Lemma~\ref{coord}, with Virasoro vector $e$ and grading
operator $H=e_1$. Write $L_e(n)=e_{n+1}$. When $W=\A_p$ and $e=\sigma_4(u)$
with $u\in E_4(p)$ and $u_0=T$, Lemma~\ref{symbol} gives $L_e(1)=L_p(1)$.
As before, $W$ is purely even. For $a\in W(d)$ set $o(a)=a_{d-1}$ if
$d\in\Z$ and $o(a)=0$ otherwise. Thus $o(a)$ preserves weight. We reserve
$a_0$ for the coefficient of $z^{-1}$ in $Y(a,z)$. Extend $o$ linearly
and put
\[
 Z_r(a)=\tr_{W(r)}o(a),\qquad Z(a)=\sum_{r\in\frac12\N}q^rZ_r(a).
\]
We first regard $Z(a)$ as a formal series in $q^{1/2}$.

\begin{proposition}\label{thermal}
The class of $\vac$ in $W/\Op(W)$ is nonzero. If $\dim W/\Op(W)<\infty$, then
\begin{equation}\label{vacuum}
 G_W<\infty,\qquad \limsup_{t\downarrow0}\e^{-G_W/t}H_W(t)>0.
\end{equation}
For $W=V$ the same conclusion holds if $[\omega]$ is algebraic in
$A(V)$. In this case there is a $\delta>0$ such that the functions
$F_y(a)/F_y(\vac)$, $a\in V$, defined in Subsection~\ref{zhu-trace},
span a finite-dimensional space modulo functions that are
$O(\e^{-\delta y})$ as $y\to\infty$.
\end{proposition}

We use the nonvanishing of the vacuum class for $W=\A_p$
in Proposition~\ref{symbol-lift} and the trace estimates for $W=V$
in Section~\ref{compare}.
For the nonvanishing of twisted Zhu algebras see also
\cite[Corollary~4.6]{H2}. We make no assumption of rationality or
$C_2$-cofiniteness.

We use the trace recursion of Zhu \cite{Z} and Dong, Li and Mason \cite{DLM3}.
We give the proof in our setting to account for the half-integral weights
and to justify convergence. The important point is to apply the commutator
formula on each weight space before summing over the weights. This reduces
the convergence question to a bound for single zero modes. The same
recursion will give the comparison of the two gradings in Section~\ref{compare}.
For a use of weighted traces in the unitary case see \cite[Sections~6 and~7]{DRXZ}.

\subsection{Bounds on traces of products of modes}
\begin{lemma}\label{trbound}
Let $W$ be as in Section~\ref{prelim} and assume that $W$ is finitely
strongly generated. Let $b^1,\ldots,b^k$ be fixed homogeneous vectors of
$W$. Suppose the product $P=b^1_{m_1}\cdots b^k_{m_k}$ has degree zero
and all the intermediate weights, including the initial weight $r$, are
between $0$ and $E$. Then
\begin{equation}\label{tracebound}
 |\tr_{W(r)}(P)|\leq C(2+E)^C\dim W(r),\qquad
 \dim W(r)\leq C\exp(C\sqrt{1+r}),
\end{equation}
where $C$ is independent of $r,E$ and the $m_i$. In fact each
eigenvalue of $P$ on $W(r)$ has absolute value at most $C(2+E)^C$.
\end{lemma}

\begin{proof}
We adapt the ordering argument in \cite[Lemma~C.1]{Liu} to the adjoint
module. Choose a finite homogeneous strong generating set $S$ of positive
weights. A mode $b_m$ with $b\in S$ changes weight by $\wt b-m-1$.
Call it raising if this number is positive. For a word $X$ in generator
modes, put
\[
 \ell(X)=\sum 2\wt b,
\]
summing over the letters $b_m$ of $X$. This integer bounds the length
of the word.

To interchange two adjacent letters use
\begin{equation}\label{comm}
 [b_m,c_n]=\sum_{j\geq0}\binom mj (b_jc)_{m+n-j}.
\end{equation}
Only finitely many states $b_jc$ occur for $b,c\in S$, $j\geq0$.
Fix expressions for them in the spanning set \eqref{strong}, homogeneous
in weight. A mode of a fixed state can be expanded on every weight space
in words of generator modes by
\begin{equation}\label{normal}
 (b_{-1}c)_n=\sum_{i<0}b_ic_{n-i-1}+\sum_{i\geq0}c_{n-i-1}b_i,\qquad
 b_{-1-j}c=\frac1{j!}(T^jb)_{-1}c\quad(j\geq0).
\end{equation}
Both sums truncate on every fixed input weight space. For example,
$(T^jb)_i=(-1)^ji(i-1)\cdots(i-j+1)b_{i-j}$. Thus the terms replacing
$b_mc_n$ in the commutator have $\ell$ at most
$2\wt(b_jc)=2\wt b+2\wt c-2j-2$. In particular $\ell$ strictly decreases.

Induction first on $\ell$ and then on inversions orders any word on $\vac$,
in a fixed total order with the raising modes on the left. Nonraising
generator modes kill $\vac$, so the ordered raising words span $W$. The
ordering is fixed within the raising modes as well. Each generator has at
most one mode of any given weight change, and positive changes are in
$\frac12\Z_{>0}$. Consequently
\[
 \e^{-tr}\dim W(r)\leq H_W(t)\leq
 \prod_{j\geq1}(1-\e^{-tj/2})^{-|S|}\leq\exp(C/t).
\]
Indeed the logarithm of the product is
$|S|\sum_{k\geq1}1/(k(\e^{tk/2}-1))\leq(2|S|/t)\sum_{k\geq1}k^{-2}$.
Taking $t=(1+r)^{-1/2}$ gives the dimension bound.

It remains to bound the eigenvalues of $P$. We first record how the
weights and coefficients change when we expand a single mode. Fix
expressions \eqref{strong} for the $b^i$ and the nonzero $b_jc$ in
\eqref{comm}. If the input and output weights of a mode of one of these
states lie between $0$ and $E'$, we claim that in its expansion the
intermediate weights are at most $E'+C_0$ and the sum of absolute values
of the coefficients is bounded by a polynomial in $1+E'$. Here $C_0\geq1$
is independent of the indices.

To see this, consider one application of \eqref{normal} to $(b_{-1}c)_n$
with homogeneous $b,c$, of input weight $r_0$ and output weight $r_1$.
The intermediate weight is
\[
 \begin{cases}
 r_1-\wt b+i+1\leq r_1,&i<0,\\
 r_0+\wt b-i-1\leq r_0+\wt b,&i\geq0.
 \end{cases}
\]
Terms of negative intermediate weight vanish. Thus there are $O(1+E')$
choices of $i$, and all indices are $O(1+E')$ since the weight change
fixes the mode index. Iterating through the fixed expressions adds only
a fixed constant to the weight bound. The number of steps is fixed, and
the derivatives contribute polynomial factors in the indices. This proves
the claim.

For a word $X$ of weight change $r$ on $\vac$, let $R(X)$ be the largest
weight encountered, including the initial and final weights. Consider all
such words with nonnegative intermediate weights and
\begin{equation}\label{wordbound}
 R(X)+C_0\ell(X)\leq C_1(1+E).
\end{equation}
A raising word has length at most $2r$ and $R(X)=r$. In the expansion
of $PX$ for such a word, each of the $k$ modes starts and ends at weights
at most $E$. Thus the intermediate weights are at most $E+C_0$ and
$\ell$ increases by at most $b_*=2\sum_i\wt b^i$. Choose $C_1$ so that
\eqref{wordbound} includes all raising words and all these expansions.
The set of words in \eqref{wordbound} is finite, since lengths and
intermediate weights are bounded and $S$ is finite.

Let $\xi$ be a nonzero left eigenvector of $P$ on $W(r)$ with eigenvalue
$\mu$. For $A>1$ normalize $\xi$ by
\[
 \max_X A^{-\ell(X)}|\xi(X\vac)|=1,
\]
where the maximum is over the words in \eqref{wordbound}. This is
possible since raising words span. We claim that for a suitable
polynomial $A=A(E)$ any maximizing word is raising.

Otherwise move its rightmost nonraising letter past the raising letters
to its right. The term with this letter all the way to the right vanishes
on $\vac$. In each interchange the reordered term has no larger
intermediate weight, since in the new order the nonraising letter acts
first. If a negative intermediate weight occurs, that term vanishes.
For each term $X'$ coming from a commutator, the estimate just proved gives
\[
 R(X')\leq R(X)+C_0,\qquad \ell(X')\leq\ell(X)-1.
\]
Thus \eqref{wordbound} is preserved. We need not order any of the
commutator terms further, since they already occur in the maximum defining
the normalization of $\xi$. There are $O(1+E)$ interchanges along the
reordered word. All mode indices are $O(1+E)$ by \eqref{wordbound}, and
the binomial coefficients in \eqref{comm} have bounded lower indices.
By the estimate for \eqref{normal}, the sum of absolute values of the
coefficients of all commutator terms is at most a fixed polynomial
$P_0(E)\geq1$. Enlarge $P_0$ to cover the expansion of $P$ on $W(r)$ as well.

Now take $A=2P_0(E)$. A maximizing word $X$ with a nonraising letter
would give
\[
 A^{\ell(X)}=|\xi(X\vac)|\leq P_0(E)A^{\ell(X)-1},
\]
a contradiction. For a maximizing raising word $X$ we can therefore expand
$PX$ within \eqref{wordbound} and obtain
\[
 |\mu|A^{\ell(X)}=|\xi(PX\vac)|\leq P_0(E)A^{\ell(X)+b_*}.
\]
Dividing by $A^{\ell(X)}$ bounds $|\mu|$ by a polynomial in $1+E$
depending only on the $b^i$ and $S$. Summing eigenvalues with their
algebraic multiplicities gives the trace estimate.
\end{proof}

In particular $|Z_r(a)|\leq C(2+r)^C\dim W(r)$ for fixed $a\in W$. The
eigenvalue bound will also be used for traces on invariant subspaces of
$W(r)$.

\subsection{The trace on one weight space}
For $a\in W(d)$ and $b\in W(d')$ write
\[
 Y[a,v]=Y(\e^{vH}a,\e^v-1)=\sum_{j\in\Z}a[j]v^{-j-1}.
\]
Each $a[j]b$ is a finite sum of vectors of weights congruent to $d+d'$
modulo $\Z$. Hence $Z_r(Y[a,v]b)=0$ if $d+d'\notin\Z$. Assume for now
that $d+d'\in\Z$. Put $\alpha=0$ or $1/2$ according as $d$ is integral
or not. For $k\in\alpha+\Z$ write
\[
 a(k)=a_{d-1+k},\qquad b(-k)=b_{d'-1-k},\qquad
 C_r(k)=\tr_{W(r)}a(k)b(-k).
\]
The mode $a(k)$ lowers weight by $k$.

\begin{lemma}\label{oneweight}
For each $r\in\frac12\N$ the series
\begin{equation}\label{oneweight-series}
 \sum_{k\in\alpha+\Z}C_r(k)\e^{-kv}
\end{equation}
converges for $\Re v>0$. It extends meromorphically to a neighborhood of
$v=0$, where its Laurent expansion is $Z_r(Y[a,v]b)$.
\end{lemma}

\begin{proof}
Choose an integer $M\geq0$ with $M>d+r-1$. Put $c_j=C_r(j+1-d)$ and
\[
 u_s=[x^{-s-1}](1+x)^M Z_r(Y(a,x)b).
\]
We have $c_j=0$ for $j$ sufficiently negative, since $b(-k)$ lowers weight
by $-k$ for $k<0$. Also $u_s=0$ for $s$ sufficiently large. In
\eqref{iterate} take $m=M$ and $n=d+d'-2-M-s$. The reverse products vanish
since $a_{M+i}W(r)=0$ for $i\geq0$. All remaining terms preserve $W(r)$.
Taking traces gives
\begin{equation}\label{finite-diff}
 u_s=\sum_{i=0}^M\binom Mi Z_r(a_{s+i}b)
   =\sum_{i\geq0}(-1)^i\binom si c_{M+s-i}.
\end{equation}
For $s\geq0$ this is a finite difference. Binomial inversion gives
\[
 c_{M+l}=\sum_{s=0}^l\binom ls u_s\qquad(l\geq0).
\]
In particular $c_{M+l}$ is a polynomial in $l$, proving absolute
convergence in \eqref{oneweight-series} for $\Re v>0$.

For $s=-l-1$ with $l\geq0$, \eqref{finite-diff} gives
\[
 u_{-l-1}=\sum_{k\geq l}\binom kl c_{M-1-k},
\]
by setting $k=l+i$. This determines the regular part as well. We obtain
the finite expression
\[
 (1+x)^M Z_r(Y(a,x)b)=\sum_{s\geq0}u_s x^{-s-1}
                    +\sum_{j<M}c_j(1+x)^{M-1-j}.
\]
Put $X=1+x$. For $|X|>1$, expand
$(X-1)^{-s-1}=\sum_{l\geq0}\binom ls X^{-l-1}$. The inversion formula
shows that the right hand side becomes $\sum_j c_j X^{M-1-j}$.
Substituting $X=\e^v$ and multiplying by $\e^{(d-M)v}$ gives
\eqref{oneweight-series} on that domain and $Z_r(Y[a,v]b)$ at $v=0$.
\end{proof}

\subsection{Zhu's recursion}
Take $0<q<1$ and put $t=-\log q$. For $\alpha=0,1/2$ define
\[
 \phi_0(v)=\tfrac12\coth(v/2),\qquad
 \phi_{1/2}(v)=\frac{1}{2\sinh(v/2)}.
\]
Pairing the positive and negative translates, put
\[
 P_\alpha(v)=\phi_\alpha(v)+\sum_{m\geq1}
    \bigl(\phi_\alpha(v+mt)+\phi_\alpha(v-mt)\bigr).
\]
The series converges normally away from its poles by the geometric
expansions below.

\begin{lemma}\label{zhurec}
Let $a,b$ be homogeneous and let $\alpha$ be determined by $\wt a$ as
above. As Laurent series at $v=0$ we have
\begin{equation}\label{recursion}
 Z(Y[a,v]b)=\tr_W q^H o(a)o(b)
     +\sum_{j\geq0}\frac{(-\partial_v)^jP_\alpha(v)}{j!}Z(a[j]b).
\end{equation}
Each coefficient is given by a convergent series in $q^{1/2}$. If
$\alpha=0$, then $Z(a[0]b)=0$.
\end{lemma}

\begin{proof}
Both assertions are immediate if $d+d'\notin\Z$. Otherwise set
$C(k)=\sum_{r\geq0}q^rC_r(k)$, still as a formal series. Since $b(-k)$ maps
$W(r)$ to $W(r+k)$ and $a(k)$ maps back, we have
\[
 \tr_{W(r+k)} b(-k)a(k)=\tr_{W(r)}a(k)b(-k).
\]
We interpret missing weight spaces as zero. Summing with the factor
$q^{r+k}$ shows that $\tr_W q^H b(-k)a(k)=q^k C(k)$. For $k<0$ there
are no negative powers left, since $C_r(k)=0$ for $r<-k$. Consequently
\begin{equation}\label{cyclic}
 \begin{aligned}
 (1-q^k)C(k)&=\tr_W q^H[a(k),b(-k)]\\
 &=\sum_{i\geq0}\binom{d-1+k}{i}Z(a_i b)
   =\sum_{j\geq0}\frac{k^j}{j!}Z(a[j]b).
 \end{aligned}
\end{equation}
For the last equality use the change of variable $x=\e^v-1$ in
\[
 \Res_x(1+x)^{d-1+k}Y(a,x)b=\Res_v\e^{kv}Y[a,v]b.
\]
In particular, for $\alpha=0$, setting $k=0$ in \eqref{cyclic} gives
$Z(a[0]b)=0$.

For $k\ne0$ expand $(1-q^k)^{-1}$ in nonnegative powers of $q^{1/2}$.
Pairing $k$ and $-k$ gives, with $k>0$ running through $\alpha+\Z$,
\begin{equation}\label{geometric}
 \begin{aligned}
 \sum_{\substack{k\in\alpha+\Z\\ k\ne0}}\frac{\e^{-kv}}{1-q^k}
 &=\sum_{k>0}\e^{-kv}+\sum_{k>0}\sum_{m\geq1}q^{km}(\e^{-kv}-\e^{kv})\\
 &=P_\alpha(v)-\tfrac12\delta_{\alpha,0}.
 \end{aligned}
\end{equation}
Indeed $\sum_{k>0}\e^{-kv}=\phi_\alpha(v)-\frac12\delta_{\alpha,0}$
for $\Re v>0$. Replacing $v$ by $mt+v$ and $mt-v$ and taking the
difference proves the second equality for $0<\Re v<t$.

We now compare coefficients of $q^r$. On the left of the desired recursion
the expansion is given by Lemma~\ref{oneweight}. On inserting \eqref{cyclic}
into the series of that lemma, the factor $k^j$ is obtained by applying
$(-\partial_v)^j$ to \eqref{geometric}. For fixed $r$, the positive powers
of $q$ up to $q^r$ in \eqref{geometric} involve only finitely many pairs
$(k,m)$. The sole infinite sum at $q^0$ is the geometric series already
evaluated. Thus the comparison on $\Re v>0$ at each fixed power of $q$
gives the same Laurent expansions at $v=0$. The constant correction
$-\frac12\delta_{\alpha,0}$ multiplies $Z(a[0]b)$ and contributes zero.
The term $k=0$, present only for integral weights, gives $\tr_W q^H o(a)o(b)$.
This proves \eqref{recursion} formally.

Finally Lemma~\ref{trbound} gives absolute convergence of the series of traces
of every single zero mode for $0<q<1$. For each fixed $N\geq0$,
\[
 \sum_{k>0}\sum_{m\geq1}k^Nq^{km}=\sum_{k>0}\frac{k^Nq^k}{1-q^k}<\infty.
\]
This controls all fixed Taylor coefficients of the double sum in
\eqref{geometric}, including those required after differentiation. Only
finitely many $a[j]b$ with $j\geq0$ are nonzero. Thus all Laurent
coefficients on the left of \eqref{recursion} and in the finite sum on the
right converge absolutely. The coefficient of $v^0$ then gives absolute
convergence of the remaining series $\sum_r q^r\tr_{W(r)}o(a)o(b)$ as well.
\end{proof}

\subsection{The change of periods}
For $y\geq1$ put
\[
 \tau=\iu/y,\qquad t=2\pi/y,\qquad q=\e^{-t},\qquad B=2\pi y.
\]
Thus $\tau B=2\pi\iu$ and $2\pi\iu\tau=-t$. We need the expansion of the
scalar function in \eqref{recursion} after the substitution $v=\tau z$.
Write $\phi=\phi_0=f-\frac12$ and $\lambda=\e^{2\pi\iu\alpha}\in\{1,-1\}$.

\begin{lemma}\label{period}
We have
\begin{equation}\label{periods}
 \tau P_\alpha(\tau z)=\phi(z)-\delta_{\alpha,0}\frac zB+R_\alpha(z),
 \qquad R_\alpha(z)=\sum_{m\geq1}\lambda^m
   \bigl(\phi(z+mB)+\phi(z-mB)\bigr).
\end{equation}
For each fixed $j\geq0$, $R_\alpha^{(j)}(0)=O_j(\e^{-B})$ as $y\to\infty$.
\end{lemma}

\begin{proof}
The series defining $P_\alpha$ is odd and
\[
 P_\alpha(v+2\pi\iu)=\lambda P_\alpha(v),\qquad
 P_\alpha(v+t)=P_\alpha(v)+\delta_{\alpha,0}.
\]
For the second equality shift the summation index in
$\sum_{m=-N}^N\phi_\alpha(v+mt)$. The two endpoint values tend to $1/2$
and $-1/2$ for $\alpha=0$ and both tend to zero for $\alpha=1/2$.

The $2\pi\iu$-periodic function $J(z)=\phi(z)+R_\alpha(z)$ is the limit
of the symmetric sums $J_N(z)=\sum_{m=-N}^N\lambda^m\phi(z+mB)$. Since
$\lambda^2=1$,
\[
 J_N(z+B)-\lambda J_N(z)=\lambda^N\bigl(\phi(z+(N+1)B)-\lambda\phi(z-NB)\bigr).
\]
The limit is $1$ for $\lambda=1$ and $0$ for $\lambda=-1$. Thus
$J(z)-\delta_{\alpha,0}z/B$ has multiplier $\lambda$ under translation by
$B$, and changes by $-\tau\delta_{\alpha,0}$ under translation by $2\pi\iu$.
These are precisely the transformation laws of $\tau P_\alpha(\tau z)$.
The two functions have possible poles only at $B\Z+2\pi\iu\Z$. At zero
both have a simple pole of residue one, so their principal parts agree
at every such point. Their difference is entire and doubly periodic with
periods $2B,2\pi\iu$. It is constant by Liouville's theorem and zero by
oddness.

For $m\geq1$ and $|\Re z|<B$ the geometric series gives
\[
 \phi(z+mB)+\phi(z-mB)=\sum_{k\geq1}\e^{-kmB}(\e^{-kz}-\e^{kz}).
\]
In particular the series and its derivatives converge normally near zero.
Since $B\geq2\pi$,
\[
 |R_\alpha^{(j)}(0)|\leq 2\sum_{k\geq1}\frac{k^j\e^{-kB}}{1-\e^{-kB}}
       \leq C_j\e^{-B}.
\]
This proves the lemma.
\end{proof}

\subsection{The trace of a Zhu product}\label{zhu-trace}
Let $c$ be the central charge and $U$ the map of Lemma~\ref{coord}. Set
\[
 B_\tau=U\tau^H,\qquad K=H-\frac c{24}\Id,\qquad
 F_y(a)=\tr_W q^K o(B_\tau a),
\]
where $\arg\tau=\pi/2$. With $q=\e^{-2\pi/y}$ we have
$Z(\vac)=H_W(2\pi/y)$. Since $g=-f'$, integration by parts and the
derivative property give
\[
 \Res_z g(z)Y(a,z)b=\Res_z f(z)Y(Ta,z)b=(Ta)\star b.
\]
Thus $\Op(W)$ is spanned by the products $(Ta)\star b$. We shall compute
$F_y(u\star b)$ and take $u=Ta$ and $u=e$ in turn.

\begin{lemma}\label{heat}
For each fixed $a\in W$ we have, as $y\to\infty$,
\begin{align}
 |F_y(a)|&\leq Cy^C Z(\vac),\qquad
 |F_y(a)|\leq Cy^C\e^{-B} Z(\vac)\quad\text{if }a\in\Op(W),\label{small}\\
 F'_y(a)&=-2\pi F_y(e\star a)+O(y^C\e^{-B}Z(\vac)).\label{heateq}
\end{align}
\end{lemma}

\begin{proof}
For the first estimate we may assume that $a$ has weight $d$. Then
$B_\tau a=\tau^d Ua$ and $q^{-c/24}$ is bounded for $y\geq1$. By
Lemma~\ref{trbound} applied to $Ua$,
\[
 |F_y(a)|\leq C\sum_{r\in\frac12\N}(2+r)^C\e^{-2\pi r/y}\dim W(r).
\]
For $r\leq Ay^2$ the polynomial factor is bounded by a power of $y$ times
a constant. Choose $A$ so large that $C\sqrt{1+r}\leq\pi r/y$ for $r>Ay^2$,
with $C$ from the dimension bound. The remaining sum is bounded by a
constant times $\sum_r(2+r)^C\e^{-\pi r/y}=O(y^{C+1})$ by differentiating
the geometric series, with $C$ enlarged to an integer. This suffices since
$Z(\vac)\geq1$.

For homogeneous $u,b$ let $\alpha=0$ or $1/2$ according as $\wt u$ is integral
or not. The grading identity and \eqref{coordeq} give
\[
 B_\tau Y(u,z)b=Y[B_\tau u,\tau z]B_\tau b,\qquad
 (B_\tau u)[j]B_\tau b=\tau^{j+1}B_\tau(u_jb).
\]
All homogeneous components of $B_\tau u$ have weights in $\alpha+\Z$.
Apply \eqref{recursion} to these components and those of $B_\tau b$, and
multiply by $q^{-c/24}$. We obtain
\begin{equation}\label{transformed}
 \begin{aligned}
 F_y(Y(u,z)b)&=\tr_W q^K o(B_\tau u)o(B_\tau b)\\
 &\quad+\sum_{j\geq0}\frac{(-\partial_z)^j}{j!}
      \bigl(\tau P_\alpha(\tau z)\bigr)F_y(u_j b).
 \end{aligned}
\end{equation}
In particular $F_y(u_0 b)=0$ for integral $\wt u$, by Lemma~\ref{zhurec}
and the second identity above.

We take the residue of \eqref{transformed} against $f$. Since
$f=\phi+1/2$ and $\phi'=1/4-\phi^2$, we have
\[
 \Res_z f(z)\phi(z)=\tfrac12,\qquad
 \Res_z f(z)\partial_z^j\phi(z)=0\quad(j\geq1).
\]
Indeed $\phi^2$ has zero residue. For $j\geq1$ the integrand is of the
form $\phi'Q(\phi)$ for a polynomial $Q$, by induction using
$\phi''=-2\phi\phi'$, and is therefore a derivative. For a power series
$r(z)$, $\Res_z f(z)r(z)=r(0)$. In particular the linear term in
\eqref{periods} contributes only for $j=1$, since $-\partial_z(-z/B)=1/B$.
Thus
\begin{equation}\label{startrace}
 \begin{aligned}
 F_y(u\star b)&=\tr_W q^K o(B_\tau u)o(B_\tau b)
   +\tfrac12 F_y(u_0b)+\frac{\delta_{\alpha,0}}B F_y(u_1b)\\
 &\quad+\sum_{j\geq0}\frac{(-1)^j}{j!}R_\alpha^{(j)}(0)F_y(u_jb).
 \end{aligned}
\end{equation}
The sum is finite and is $O(y^C\e^{-B}Z(\vac))$ by Lemma~\ref{period}
and the first estimate in \eqref{small}. The term in $u_0b$ is needed
for nonintegral weights. For instance, if $u,b\in W(1/2)$ with $u_0b=\vac$,
then $u_jb=0$ for $j\geq1$ and $o(B_\tau u)=0$. Since $R_{1/2}$ is odd,
\eqref{startrace} gives $F_y(u\star b)=F_y(\vac)/2$.

First take $u=Ta$ with $a$ homogeneous. We have
\[
 B_\tau T=\tau(T+H)B_\tau,\qquad o(B_\tau Ta)=0.
\]
In fact $\tau^HT=\tau T\tau^H$ and $UTU^{-1}=T+H$ by Lemma~\ref{coord}.
Also $o(Tv)=-o(Hv)$ by the derivative property for integral weights,
and both sides vanish for nonintegral weights. Now $(Ta)_0=0$ and
$(Ta)_1=-a_0$. If $a$ has integral weight, $F_y(a_0b)=0$. Otherwise
$\delta_{\alpha,0}=0$. Thus only the sum in \eqref{startrace} remains.
This proves the second estimate in \eqref{small}.

Next take $u=e$ and $b=a\in W(d)$. By Lemma~\ref{coord}, $o(B_\tau e)=\tau^2 K$.
Since $F_y(e_0a)=F_y(Ta)=0$ and $e_1a=da$, \eqref{startrace} gives
\begin{equation}\label{heatprod}
 F_y(e\star a)=\tau^2\tr_W q^K K o(B_\tau a)+\frac dB F_y(a)
                  +O(y^C\e^{-B}Z(\vac)).
\end{equation}
On each compact interval of $y\geq1$ the trace and its derivative converge
uniformly by Lemma~\ref{trbound}, since differentiation introduces at most
one further factor linear in the weight. From $B_\tau a=\tau^d Ua$ and
$q=\e^{-2\pi/y}$ we get
\[
 F'_y(a)=-\frac dy F_y(a)-2\pi\tau^2\tr_W q^K K o(B_\tau a).
\]
Adding $2\pi$ times \eqref{heatprod} cancels both the trace term and the
term in $d$, since $B=2\pi y$. This proves \eqref{heateq}.
\end{proof}

\subsection{The vacuum character}\label{vacchar}
\begin{proof}[Proof of Proposition~\ref{thermal}]
Write $h(y)=H_W(2\pi/y)$. Since $B_\tau\vac=\vac$,
\[
 F_y(\vac)=\e^{2\pi c/(24y)}h(y).
\]
In particular $|F_y(\vac)|/h(y)\to1$. The second estimate in \eqref{small}
would make this limit zero if $\vac\in\Op(W)$. This proves the first
assertion. Also $G_W<\infty$ by the partition bound in Lemma~\ref{trbound}.

Put $Da=-2\pi e\star a$. If $\dim W/\Op(W)<\infty$, the images of
$\vac,D\vac,D^2\vac,\ldots$ are linearly dependent. Thus for $a=\vac$
we have a relation
\[
 D^l a-\sum_{j=0}^{l-1}c_jD^ja\in\Op(W),\qquad l\geq1.
\]
In the case $W=V$, $e=\omega$, algebraicity of $[\omega]$ gives such a
relation simultaneously for all $a\in V$. Indeed, by Lemma~\ref{coord},
$D$ corresponds on $A(V)$ to left multiplication by
$-2\pi([\omega]-(c/24)[\vac])$. We may therefore take
$X^l-\sum_{j<l}c_jX^j$ to be any monic polynomial annihilating this
element. We keep the same $l$ and the same coefficients for all $a$.

For the column $\mathbf F_a(y)=(F_y(D^ja))_{0\leq j<l}$,
\eqref{small} and \eqref{heateq} give
\begin{equation}\label{system}
 \mathbf F_a'(y)=M\mathbf F_a(y)+\mathbf r_a(y),\qquad
 \|\mathbf r_a(y)\|\leq C_a y^{C_a}\e^{-2\pi y}h(y).
\end{equation}
Indeed $(Mv)_j=v_{j+1}$ for $0\leq j<l-1$ and
$(Mv)_{l-1}=\sum_{j=0}^{l-1}c_jv_j$. Only the last equation uses the
estimate on $\Op(W)$, for the single relation above.

Set $L=G_W/(2\pi)$, $A=M-L\Id$ and $X_a(y)=\e^{-Ly}\mathbf F_a(y)$.
Since $\limsup_{y\to\infty}y^{-1}\log h(y)=L$, \eqref{small} gives
$X_a(y)=O_{a,\epsilon}(\e^{\epsilon y})$ for every $\epsilon>0$, and
\eqref{system} gives $X_a'=AX_a+O_a(\e^{-\pi y})$. Hence for some
$\delta>0$ independent of $a$,
\[
 X_a(y)=\e^{yA}v_a+O_a(\e^{-\delta y}),
\]
where $v_a$ lies in the sum of the generalized eigenspaces of $A$ for
eigenvalues with real part zero. To see this, work on each Jordan block
$J$ with eigenvalue $\mu$ and denote the projected error by $r$. For
$\Re\mu<0$, both the homogeneous solution and
$\int_1^y\e^{(y-s)J}r(s)\,ds$ decay exponentially. For $\Re\mu\geq0$
write the solution as
\[
 \e^{yJ}v-\int_y^\infty \e^{(y-s)J}r(s)\,ds.
\]
The integral is $O_a(\e^{-\pi y})$. If $\Re\mu>0$, the bound for every
$\epsilon>0$ forces $v=0$. There are only finitely many blocks.

For the vacuum, $v_{\vac}\ne0$, since otherwise
$\limsup_{y\to\infty}y^{-1}\log h(y)\leq L-\delta$. In Jordan
coordinates the entries of $\e^{yA}v_{\vac}$ are polynomials times
exponentials of modulus one. If $k$ is the largest degree of these
polynomials, $\|\e^{yA}v_{\vac}\|$ is bounded above and below by positive multiples of
$y^k$ for large $y$. To pass to the first entry, observe that
\[
 \|w\|\leq C\max_{-1\leq s\leq0}|(\e^{sA}w)_0|.
\]
Indeed the right hand maximum defines a norm, since the derivatives at
zero of orders $0,\ldots,l-1$ recover the entries of $w$ successively
by the first $l-1$ rows of $M$. Apply this to $w=\e^{yA}v_{\vac}$.
For $-1\leq s\leq0$, $|F_{y+s}(\vac)|\leq C h(y)$ by monotonicity.
Thus $y^k\leq C\e^{-Ly}h(y)+O(\e^{-\delta y})$. The reverse bound follows
from the first entry alone. Consequently, for some $B_1,B_2>0$,
\[
 B_1 y^k\e^{Ly}\leq h(y)\leq B_2y^k\e^{Ly}\qquad(y\gg1),
 \qquad 0\leq k\leq l-1.
\]
This proves \eqref{vacuum}. For $W=V$ under the algebraicity hypothesis,
division by $\e^{-Ly}F_y(\vac)$ now gives
\[
 \frac{F_y(a)}{F_y(\vac)}
   =\frac{(\e^{yA}v_a)_0}{\e^{-Ly}F_y(\vac)}+O_a(\e^{-\delta y}).
\]
The first term ranges over a space of dimension at most $l$, as required.

\end{proof}

Returning to $V$, we obtain a sufficient condition for $p\in X_V$ to
belong to $\X\gr A(V)$.
\begin{corollary}\label{lift}
Let $V$ be a finitely strongly generated vertex operator algebra of CFT
type and let $p\in X_V$. If $e\in E_4(p)$ and $e_0=T$, then $p(\ker\eta_V)=0$.
\end{corollary}
\begin{proof}
By Proposition~\ref{symbol-lift}, $\A_p$ is finitely strongly generated
and $\sigma_4(e)$ is a Virasoro vector giving its grading. The first
assertion of Proposition~\ref{thermal} gives $\vac\notin\Op(\A_p)$
without any assumption on the dimension of $\A_p/\Op(\A_p)$.
Proposition~\ref{symbol-lift} now gives the result.
\end{proof}

\begin{remark}\label{moregeneral}
The estimates in \eqref{small} and the nonvanishing of the vacuum class
extend to a purely even vertex algebra $W$ graded by $\frac1N\Z$, bounded
below by $r_*$, with finite dimensional weight spaces. Assume $e\in W(2)$
satisfies $e_0=T$, $e_1=H$. Give the members of a finite homogeneous strong
generating set positive integral filtration degrees, unchanged by $T$.
Suppose that for generators $a,b$ and $i\geq0$, $a_ib$ can be expressed
by words \eqref{strong} of filtration degree strictly less than the sum of
the degrees of $a$ and $b$. Here we use $K=H$. We indicate the modifications
since $e$ need not be a Virasoro vector.

In Lemma~\ref{trbound} take $\ell$ to be the sum of the filtration degrees
and apply the words to a homogeneous basis of $W_{\leq0}$. A raising word
ending in weight $r$ has length at most $N(r-r_*)$. When a nonraising mode
reaches the right end, evaluate it on the basis vector. Only finitely many
such modes act nontrivially on $W_{\leq0}$, so the coefficients are bounded
and $\ell$ drops by at least one. Taking the maximum over the basis vectors
as well gives the same proof with the weights measured from $r_*$. In
particular the trace bound is unchanged up to constants.

For the change of coordinate start with $\exp(e_2/2)$. At step $j\geq2$ the
error in conjugating $T$ to $T+H$ in degree $1-j$ is a finite sum of modes
$a_i$ with $i\geq0$, by the commutator formula. For each such term
$[a_{i+1}/(i+1),T]=a_i$. Left multiplication by the exponential of the
negative sum of these primitives removes the error in that degree. The
degree bounds in Lemma~\ref{coord} now use $r_*$ in place of zero.

For nonintegral $d$ take $0<\alpha<1$ with $d+\alpha\in\Z$. In
Lemma~\ref{oneweight} use $k\in\alpha+\Z$. The negative frequencies are
the negatives of the positive elements of $1-\alpha+\Z$. Their geometric
series gives
\[
 \phi_\alpha(v)=\frac{\e^{-\alpha v}}{1-\e^{-v}},\qquad
 \phi_\alpha(-v)=-\phi_{1-\alpha}(v).
\]
Thus \eqref{recursion} holds with
$P_\alpha(v)=\sum_{m\in\Z}\phi_\alpha(v+mt)$, using series in $q^{1/N}$
with finitely many negative powers. For the residue with $u=Ta$ only
derivatives of positive order are needed, since $(Ta)_0=0$. Write
$\lambda=\e^{-2\pi\iu\alpha}$. Then
\[
 \partial_z\bigl(\tau P_\alpha(\tau z)\bigr)
   =\sum_{m\in\Z}\lambda^{-m}\phi'(z+mB).
\]
Indeed both sides have period $2\pi\iu$, multiplier $\lambda$ under
$z\mapsto z+B$ and the same principal part at zero. The difference is
entire with periods $2\pi\iu,NB$, hence constant, and $\lambda\ne1$
forces it to vanish. The terms $m\ne0$ and their fixed derivatives at
zero are $O(\e^{-B})$ as before. The integral case is unchanged. This
proves \eqref{small} and the assertion about the vacuum.
\end{remark}

\section{Comparison of characters}\label{compare}
In this section we show that $G_{\A_p}=G_V$ for all $p\in X_V$. For this
it suffices to bound the ratio $H_{\A_p}(t)/H_V(t)$ above and below by
constant multiples of powers of $t$. To apply \eqref{vacuum} when
$[\omega]$ is algebraic in $A(V)$, we need the stronger estimate
\[
 H_{\A_p}(t)\geq c_1 H_V(t)\qquad(0<t\leq1)
\]
for some constant $c_1>0$. By Corollary~\ref{ranks}, it suffices to prove
this estimate for $p=\varepsilon$.

\subsection{The grading at \texorpdfstring{$\varepsilon$}{the origin}}
Let $p=\varepsilon$. We first determine when there exists $u\in V_1$ such
that $e=\omega+Tu$ belongs to $E_4$. Since $e_0=T$, it follows from the
grading that the only condition to check is $e_2V_1=0$. Define a symmetric
bilinear form $\kappa$ and a linear functional $\beta$ on $V_1$ by
\[
 u_1v=\kappa(u,v)\vac,\qquad L(1)u=\beta(u)\vac\qquad(u,v\in V_1).
\]
Since $(\omega+Tu)_2=L(1)-2u_1$, the condition is equivalent to
$\beta=2\kappa(u,-)$. As $V_1$ is finite dimensional, such a $u$ exists
if and only if $\beta$ vanishes on $\rad\kappa$.

\begin{lemma}\label{radical}
If $V$ is simple and $u\in\rad\kappa$, then $u_0$ acts locally nilpotently
on $V$. If in addition $V$ is finitely strongly generated and
$[\omega]$ is algebraic in $A(V)$, then $\beta(u)=0$.
\end{lemma}

\begin{proof}
At $p=\varepsilon$, the spaces $E_i$ and $\G^s_\varepsilon V$ are
homogeneous for $H$. Indeed, to test $\varepsilon(a_m b)$ for homogeneous
$b$ one uses only the component of $a$ of weight $m+1-\wt b$. Now
$\varepsilon(a_0 b)=0$ for $a,b$ of positive weight, and $\varepsilon(a_1 b)$
can be nonzero on these spaces only when $a,b\in V_1$. Since $a_m\vac=0$
for $m\geq0$, this gives
\[
 E_2=V_{>0},\qquad E_3=\rad\kappa\oplus V_{\geq2}.
\]
Put $v_j=u_{-1}^j\vac$ for $j\geq0$. Since $u\in E_3$, the vector $v_j$ has
weight $j$ and belongs to $\G_\varepsilon^{3j/2}V$. Applying \eqref{productG}
with mode index $j-1$ gives
\[
 o(v_j)\G_\varepsilon^s V\subset\G_\varepsilon^{s+j/2}V.
\]
Here separation uses simplicity alone. Indeed \eqref{productG} makes
$\bigcap_s\G_\varepsilon^s V$ an ideal, and it misses $\vac$ since the
vanishing in Lemma~\ref{properG} does not require finite strong generation.
The filtration on each $V_n$ therefore terminates. Thus $o(v_j)$ is
nilpotent on $V_n$ for $j>0$. Taking $j=1$ proves the first assertion.

Suppose now that $V$ is finitely strongly generated and $[\omega]$ is
algebraic in $A(V)$. By skew symmetry $2u_0u=Tu_1u=0$, and $u_1u=0$ by the
choice of $u$. Higher products vanish by weight. Thus all modes of $u$
commute, and $u_m v_j=0$ for $m\geq0$. For $m\geq1$ the commutator formula
gives
\[
 [L(m),u_{-1}]=u_{m-1}+\delta_{m,1}\beta(u)\Id.
\]
Thus $L(1)v_j=j\beta(u)v_{j-1}$ for $j>0$ and $L(m)v_j=0$ for $m\geq2$.
Since $L(m)$ for $m\geq2$ kills every $v_i$, Lemma~\ref{coord} gives
\[
 Uv_j=\exp(L(1)/2)v_j=\sum_{i=0}^j\binom ji
             \bigl(\beta(u)/2\bigr)^{j-i}v_i.
\]
Only $v_0$ contributes to the trace by nilpotence, and
$B_\tau v_j=(\iu/y)^jUv_j$. Hence
\[
 \frac{F_y(v_j)}{F_y(\vac)}=\left(\frac{\iu\beta(u)}{2y}\right)^j.
\]
By Proposition~\ref{thermal} there are constants $c_j$, only finitely
many nonzero and not all zero, such that
\[
 \sum_j c_j\frac{F_y(v_j)}{F_y(\vac)}=O(\e^{-\delta y}).
\]
Thus, for $P(X)=\sum_j c_jX^j$, we have
\[
 P\left(\frac{\iu\beta(u)}{2y}\right)=O(\e^{-\delta y}).
\]
If $\beta(u)\ne0$, the left hand side is a nonzero polynomial in $1/y$.
Multiplication by the power of $y$ corresponding to its first nonzero term
gives a nonzero limit, a contradiction.
\end{proof}

For $u\in V_1$ satisfying $\beta=2\kappa(u,-)$, the grading operator
associated to $\omega+Tu$ is $H-u_0$. Thus the contribution of a common
eigenvector of $H$ and $u_0$ to the character is multiplied by
$\e^{t\lambda}$, where $\lambda$ is its $u_0$-eigenvalue.

We control this change by applying \eqref{startrace} to successive
$(-1)$-products of $u$.

\begin{lemma}\label{moment}
Suppose that $V$ is finitely strongly generated and $[\omega]$ is
algebraic in $A(V)$. Let $u\in V_1$ be such that $u_0$ is
diagonalizable on $V$ with real eigenvalues. Set
$V_n(\lambda)=\{v\in V_n\mid u_0v=\lambda v\}$. Then
\begin{equation}\label{momentest}
 \sum_{n,\lambda}(t\lambda)^2\e^{-tn}\dim V_n(\lambda)\leq C H_V(t)
    \qquad(0<t\leq1).
\end{equation}
\end{lemma}

\begin{proof}
Write $v_j=u_{-1}^j\vac$ as before and put $v_{-1}=0$. Skew symmetry gives
$u_0u=0$. Thus $[u_m,u_n]=m\delta_{m+n,0}\kappa(u,u)\Id$, and
\[
 u_0v_j=0,\qquad u_1v_j=j\kappa(u,u)v_{j-1},\qquad u_iv_j=0\quad(i\geq2).
\]
In particular, since $f(z)=z^{-1}+1/2+z/12+\cdots$,
\begin{equation}\label{ustar}
 u\star v_j=v_{j+1}+\frac{j}{12}\kappa(u,u)v_{j-1}.
\end{equation}
Use the notation of Section~\ref{trace}, with $W=V$, $e=\omega$, $y=2\pi/t$.
For each eigenvalue $\lambda$ of $u_0$ let
\[
 V(\lambda)=\bigoplus_n V_n(\lambda),\qquad
 T_{\lambda,j}=\tr_{V(\lambda)}q^K o(B_\tau v_j).
\]
We may use \eqref{startrace} with $b=v_j$ on each $V(\lambda)$. Indeed,
$u_0$ is a derivation and $u_0\omega=-Tu+Tu-\frac12T^2L(1)u=0$ by skew
symmetry. Hence $u_0$ commutes with all $L(i)$ and with $U$. Each homogeneous
component of $B_\tau u$ and $B_\tau v_j$ is killed by $u_0$, so its modes
preserve $V(\lambda)$. The Jacobi identity and the cyclic trace calculation
\eqref{cyclic} therefore hold on these spaces. The eigenvalue estimate in
Lemma~\ref{trbound} applies on each invariant subspace with the same constant.
This justifies convergence as in Lemma~\ref{zhurec} and gives
$\sum_\lambda T_{\lambda,j}=F_y(v_j)$ absolutely.

Since $Uu=u+\beta(u)\vac/2$, the operator $o(B_\tau u)$ acts on
$V(\lambda)$ as $\tau(\lambda+\beta(u)/2)$. Combining \eqref{ustar}
and \eqref{startrace}, we have
\[
 T_{\lambda,j+1}=\tau\bigl(\lambda+\beta(u)/2\bigr)T_{\lambda,j}
  +j\kappa(u,u)\left(\frac1B-R'_0(0)-\frac1{12}\right)T_{\lambda,j-1}.
\]
Here $T_{\lambda,-1}=0$. Since $\tau=\iu t/(2\pi)$ and the coefficient in
parentheses is bounded, induction gives
\[
 T_{\lambda,j}=P_{j,t}(t\lambda)\,T_{\lambda,0},\qquad
 P_{j,t}(x)=\left(\frac{\iu}{2\pi}\right)^jx^j+\sum_{l<j}c_{jl}(t)x^l,
\]
where for fixed $j$ all $c_{jl}(t)$ are bounded on $0<t\leq1$.

Apply the last assertion of Proposition~\ref{thermal} to the even
subsequence $v_0,v_2,\ldots$. Since $F_y(v_0)/F_y(\vac)=1$, there are an
even $m\geq2$ and constants $b_j$ such that
\[
 \frac{F_y(v_m)}{F_y(\vac)}
  +\sum_{\substack{0\leq j<m\\ j\ {\rm even}}}
           b_j\frac{F_y(v_j)}{F_y(\vac)}=O(\e^{-\delta y}).
\]
Recall that $T_{\lambda,0}=q^{-c/24}\sum_n\e^{-tn}\dim V_n(\lambda)$.
Substituting the preceding formulas and multiplying by
$(2\pi/\iu)^m H_V(t)$, we obtain
\[
 \left|\sum_{n,\lambda}P_t(t\lambda)\e^{-tn}\dim V_n(\lambda)\right|
   \leq C H_V(t),
\]
where
\[
 P_t=(2\pi/\iu)^m\left(P_{m,t}+
        \sum_{\substack{j<m\\ j\ {\rm even}}}b_jP_{j,t}\right).
\]
The estimate for $t$ bounded away from zero follows also from absolute
convergence. The polynomial $P_t$ is monic of even degree with bounded
lower coefficients. Hence $\Re P_t(x)\geq x^2/2-C'$ for real $x$, uniformly
in $t$. Indeed for $|x|$ large the lower terms are bounded by $|x|^m/2$,
and on the remaining bounded interval they are uniformly bounded.
Taking real parts proves \eqref{momentest}.
\end{proof}

\begin{proposition}\label{origin}
Suppose $V$ is simple and finitely strongly generated and
$[\omega]$ is algebraic in $A(V)$. Then for some $u\in V_1$ there
is an isomorphism of graded vertex algebras
\begin{equation}\label{originiso}
 (V,H-u_0)\simeq(\A_\varepsilon,H_\varepsilon).
\end{equation}
In particular, $2u_0$ is semisimple with integral eigenvalues. For some $c_1>0$,
\begin{equation}\label{originlower}
 H_{\A_\varepsilon}(t)\geq c_1H_V(t)\qquad(0<t\leq1).
\end{equation}
\end{proposition}

\begin{proof}
By Lemma~\ref{radical} we can choose $u\in V_1$ with
$\beta(x)=2\kappa(u,x)$ for all $x\in V_1$. Then
$\varepsilon(L(1)-2u_1)=0$, so $e=\omega+Tu$ belongs to $E_4$ and
satisfies $e_0=T$, $e_1=H-u_0$.

For $p=\varepsilon$, the splitting in Lemma~\ref{splitD} can be obtained
in $V$ itself. Indeed, each $E_i$ and hence each $\G^s V$ is homogeneous
with respect to $H$, and $D=H-u_0$ commutes with $H$. On each
finite-dimensional space $V_n$ the filtration is separated by
Theorem~\ref{tangent} and has only finitely many nonzero successive
quotients. Since $D-d$ annihilates the quotient of degree $d$, the product
of $D-d$ over these distinct degrees annihilates $V_n$. The corresponding
polynomial has simple roots. Thus $D$ is semisimple on $V_n$, and the
lifts in Lemma~\ref{splitD} are eigenvectors in $V_n$ for symbols
represented by vectors in $V_n$. Every symbol has a representative in a
finite sum of the $V_n$. It follows that $a\mapsto\sum_d\pi_d a$ is a
bijection, with only finitely many terms for each $a$. By
\eqref{finite-modes} this map respects the vertex operators. This proves
\eqref{originiso}. Since $H$ and $D$ are simultaneously diagonalizable
with integral and half-integral eigenvalues, respectively, $2u_0=2(H-D)$
is semisimple with integral eigenvalues.

By Proposition~\ref{symbol-lift} and Lemma~\ref{trbound},
$H_{\A_\varepsilon}(t)$ converges for $t>0$. Choose $M>0$ with $C/M^2\leq1/2$
in \eqref{momentest}. Then
\[
 \sum_{|t\lambda|>M}\e^{-tn}\dim V_n(\lambda)\leq \frac C{M^2}H_V(t).
\]
Here and below the sum is over all pairs $(n,\lambda)$ satisfying the
indicated condition. On the remaining spaces $\e^{t\lambda}\geq\e^{-M}$.
Consequently
\[
 H_{\A_\varepsilon}(t)=\sum_{n,\lambda}\e^{-t(n-\lambda)}\dim V_n(\lambda)
       \geq\tfrac12\e^{-M}H_V(t),
\]
as desired.
\end{proof}

\subsection{Comparison at an arbitrary point}
We now compare the two characters at an arbitrary point $p$. We no longer
assume that $[\omega]$ is algebraic in $A(V)$. Let $V$ be a simple
vertex operator algebra of CFT type strongly generated by $a^1,\ldots,a^l$
of positive weights $d_1,\ldots,d_l$, respectively. Set
\[
 L(t)=\prod_{i=1}^l\prod_{r=1}^{d_i}(1-\e^{-tr}),\qquad
 \delta_p=\dim R(V)_{\mathfrak m_p},\qquad\mathfrak m_p=\ker p.
\]
Here $\delta_p$ is the Krull dimension of the local ring of $R(V)$ at
$\mathfrak m_p$.

\begin{theorem}\label{comparison}
For every $p\in\X R(V)$ and $0<t\leq1$ we have
\begin{equation}\label{compareestimate}
 L(t)H_V(t)\leq H_{\A_p}(t)\leq C_p t^{-2\delta_p}L(t)^{-1}H_V(t).
\end{equation}
In particular, $G_{\A_p}=G_V$. If $V$ is self-contragredient, then
$H_{\A_p}(t)\geq H_V(t)$ for all $t>0$.
\end{theorem}

\begin{proof}
We first prove an inequality used in both estimates. Let $\mathcal D$ be
a set of monomials in commuting variables $X_{i,r}$, $1\leq i\leq l$,
$r\geq1$, closed under taking divisors. Identify each monomial with its
family of exponents $\alpha=(\alpha_{i,r})$. We claim that
\begin{equation}\label{downset}
 \sum_{\alpha\in\mathcal D}\e^{-t\sum_{i,r}(r+d_i)\alpha_{i,r}}
 \geq L(t)\sum_{\alpha\in\mathcal D}\e^{-t\sum_{i,r}r\alpha_{i,r}}.
\end{equation}
Restrict first to variables with $r\leq N$. Put $z_{i,r}=\e^{-tr}$ and
multiply the sum of the monomials at these values by $\prod_{i,r}(1-z_{i,r})$.
Fix the exponents of all variables except one, say $X_{i,r}$. If any
exponent is allowed, the possible exponents of this variable form an initial
interval. For $z=z_{i,r}$ its contribution to the normalized sum is
\[
 (1-z)\sum_{a=0}^m z^a=1-z^{m+1}
\]
or $1$ if there is no upper bound. This quantity can only increase when
$z$ is replaced by $\e^{-t(r+d_i)}$. Repeating for each variable gives
\eqref{downset} for the restricted sums with $L(t)$ replaced by
\[
 \prod_{i=1}^l\prod_{r=1}^N\frac{1-\e^{-tr}}{1-\e^{-t(r+d_i)}}
 =L(t)\prod_{i=1}^l\prod_{r=N+1}^{N+d_i}(1-\e^{-tr})^{-1}.
\]
Now let $N\to\infty$. The sums converge since they are bounded by the
corresponding products over all monomials.

\smallskip
\noindent
\emph{The lower bound.}
Since $V$ is simple, the contragredient module $V'$ is irreducible and
is generated by $\varepsilon$. Clearly $H_{V'}=H_V$. We will construct
a basis of $V'$ and use it to obtain linearly independent elements in
the continuous dual of $V$ with respect to $\G_p$.

Filter $V'$ by the sum of the weights of the $a^i$ in arbitrary words of
their modes applied to $\varepsilon$. The corresponding symbols commute,
since each commutator replaces two generators by a singular product of
smaller weight. Expressing the product in strong generators and using the
normal product formula preserves the strict inequality. A mode of
nonpositive weight change kills the cyclic generator in the associated
graded and commutes there with all remaining symbols. Indeed a mode
of negative degree kills $\varepsilon$, and one of degree zero sends
$\varepsilon$ to a scalar multiple of itself, of filtration degree zero.
It therefore annihilates the whole graded module. This leaves a cyclic
module over the polynomial algebra with variables $X_{i,r}$ of positive
weight change $r$.

The standard monomials for the initial ideal of its annihilator form a set
$\mathcal D$ closed under divisors. One can choose them weight by weight
using a multiplicative monomial order. Only finitely many monomials
have a given weight, so this amounts to elimination in finite dimensional
spaces. Lift the standard monomials in a fixed order to words on
$\varepsilon$. By \eqref{opp} the operator for $X_{i,r}$ is the following
finite sum
\[
 (a^i)^{V'}_{d_i-1-r}=(-1)^{d_i}\sum_{j\geq0}\frac1{j!}
              \bigl((L(1)^ja^i)_{d_i-1+r-j}\bigr)^{\mathrm t}.
\]
Apply the same products of transposed modes to $p$. With respect to the
original grading, the component of $p$ of least weight is $\varepsilon$.
The components of least weight of the resulting functionals are therefore
the chosen basis vectors of $V'$. In particular, the functionals are
linearly independent.

The index $m=d_i-1+r-j$ of each mode in the preceding formula satisfies
$m+1\leq r+d_i$. Thus the functionals corresponding to standard monomials
with $\sum_{i,r}(r+d_i)\alpha_{i,r}\leq b$ belong to $F_b W_p$. By
\eqref{dualbounds}, their number is at most $\sum_{d\leq b}\dim\A_p(d)$.
Take $b=k/2$, multiply by $(1-q)q^k$ with $q=\e^{-t/2}$ and sum over
$k\geq0$. An entry of degree $d$ contributes
$(1-q)\sum_{k\geq2d}q^k=\e^{-td}$. Hence
\[
 H_{\A_p}(t)\geq\sum_{\alpha\in\mathcal D}\e^{-t\sum_{i,r}(r+d_i)\alpha_{i,r}}
   \geq L(t)H_V(t),
\]
where the last inequality is \eqref{downset} with the original weights $r$
on $V'$.

\smallskip
\noindent
\emph{The upper bound.}
By \eqref{ranktransform} we need an upper bound on the ranks of the forms
$B_{n-1}$. For this we use Li's decreasing filtration $L^jV$ \cite{L4},
spanned by words \eqref{strong} with arbitrary homogeneous inputs and
$\sum_i j_i\geq j$. Write $R=R(V)$, $R_+=\bigoplus_{i>0}R_i$ and
\[
 M_j=L^jV/L^{j+1}V,\qquad \mu_j=\dim M_j/R_+M_j.
\]
By \cite[Proposition~3.8 and Corollary~4.3]{L4}, $\gr_L V$ is generated
by $R$ and its derivatives. Thus $M_j$ is a finitely generated graded
$R$-module. Indeed, the positive derivatives in a monomial of Li
degree $j$ have orders adding up to $j$, leaving only finitely many choices.
Lifting a homogeneous basis of $M_j/R_+M_j$ and using induction on the
original weight, we obtain $\mu_j$ generators of $M_j$. Modulo the ideal
generated by $R_+$, the remaining generators $T^r\bar a^i$, $r\geq1$,
have Li degree $r$ and original weight $r+d_i$. Choose a basis of standard
monomials homogeneous for both gradings. The sum in \eqref{downset} with
weights $r$ counts these monomials by Li degree. The sum with weights
$r+d_i$ counts them by their original weights and is at most $H_V(t)$
since we have passed to a quotient. Hence
\begin{equation}\label{mus}
 \sum_{j\geq0}\mu_j\e^{-tj}\leq L(t)^{-1}H_V(t).
\end{equation}

Fix $n\geq1$ and set $k=\lceil n/2\rceil$. Since $n-1\geq0$,
\cite[Proposition~2.11, (2.37)]{L4} gives
\[
 (L^kV)_{n-1}L^kV\subset L^{2k-n+1}V\subset L^1V=C_2(V).
\]
Thus $L^kV$ is totally isotropic for $B_{n-1}$.
Put $D_n=\rad B_{n-1}$ and let $I$ be the image of $L^kV$ in $V/D_n$.
The induced form on $V/D_n$ is nondegenerate and is symmetric or alternating
by \eqref{skew}. Since $I\subset I^\perp$, we have
\[
 \dim I\leq\dim I^\perp=\rho_n(p)-\dim I=\dim Q,\qquad
 Q=V/(D_n+L^kV).
\]
It follows that $\rho_n(p)=\dim I+\dim Q\leq2\dim Q$.

Give $Q$ the induced Li filtration. The maps $M_j\to\gr_L^jQ$ are
surjections of vector spaces, with zero target for $j\geq k$. For $j<k$
we claim that $\mathfrak m_p^{n+1}M_j$ maps to zero. All products here are
taken in $\gr_L V$ before projecting to $\gr_L Q$.

For $b\in\ker p$, $u,v\in V$ and $m\in\Z$, the normal product formula
\eqref{normal} gives
\[
 p\bigl((b_{-1}u)_m v\bigr)=\sum_{j\geq0}p\bigl(u_{m-1-j}b_jv\bigr).
\]
Indeed $p(b_iV)=0$ for $i<0$. Each application lowers the mode index by
at least one. Starting at $m=n-1$ and applying this identity $n+1$ times
gives
\[
 b^{i_1}_{-1}\cdots b^{i_{n+1}}_{-1}u\in D_n,\qquad
 b^{i_1},\ldots,b^{i_{n+1}}\in\ker p,
\]
since the final indices are at most $-2$ and $p(C_2(V))=0$. Taking
$u\in L^jV$ gives representatives of the products of $n+1$ elements of
$\mathfrak m_p$ with the class of $u$ in $M_j$. This proves the claim.
Using the $\mu_j$ generators of $M_j$ and the Hilbert--Samuel estimate at
$\mathfrak m_p$ gives
\begin{equation}\label{rankupper}
 \rho_n(p)\leq 2\dim Q\leq 2\dim(R/\mathfrak m_p^{n+1})
   \sum_{0\leq j<n/2}\mu_j
 \leq C_p(1+n)^{\delta_p}\sum_{0\leq j<n/2}\mu_j.
\end{equation}
Here $R/\mathfrak m_p^{n+1}$ is unchanged by localization at $\mathfrak m_p$,
and its length equals its dimension over $\C$.

The polynomial algebra on the positive derivatives gives
$\mu_j\leq\exp(C\sqrt{j+1})$ by the partition estimate. For $n>A/t^2$,
with $A$ sufficiently large, the right-hand side of \eqref{rankupper}
times $q^n=\e^{-tn/2}$ is bounded by $C\e^{-tn/4}$. Its contribution
to \eqref{ranktransform} is bounded independently of $t$.
Indeed $(1-q)\sum_{n\geq0}q^{n/2}=1+\sqrt q$. For $n\leq A/t^2$
use $(1+n)^{\delta_p}\leq Ct^{-2\delta_p}$, interchange the sums and use
$\sum_{n>2j}q^n=q^{2j+1}/(1-q)$. The factor $1-q$ in \eqref{ranktransform}
cancels the denominator. Inserting \eqref{mus} proves the upper bound.

Thus both series converge for $t>0$, and the logarithms of the two
comparison factors are $O(\log(1/t))$ as $t\downarrow0$. Multiplying
by $t$ and taking the upper limit gives $G_{\A_p}=G_V$.

Finally, if $V$ is self-contragredient, then $L(1)V_1=0$ by the invariant
form \cite{L1}. Thus $\omega$ itself lies in $E_4$ at $\varepsilon$.
The splitting argument in the proof of \eqref{originiso} now applies with
$u=0$, without any assumption on $A(V)$. Hence $\A_\varepsilon\simeq V$
with its original grading, and \eqref{ranks2}--\eqref{ranktransform} give
$H_{\A_p}(t)\geq H_V(t)$.
\end{proof}

\begin{corollary}\label{prefactor}
If $V$ satisfies the hypotheses of Theorem~\ref{main} and
$[\omega]$ is algebraic in $A(V)$, then for every $p\in\X R(V)$
\[
 G_{\A_p}=G_V<\infty,\qquad \limsup_{t\downarrow0}\e^{-G_V/t}H_{\A_p}(t)>0.
\]
\end{corollary}
\begin{proof}
Theorem~\ref{comparison} gives equality of the exponential rates. For the
second assertion we use the stronger lower bound
\[
 H_{\A_p}(t)\geq H_{\A_\varepsilon}(t)\geq c_1H_V(t)\qquad(0<t\leq1)
\]
from Corollary~\ref{ranks} and Proposition~\ref{origin}. Multiply by
$\e^{-G_V/t}$ and apply Proposition~\ref{thermal} to $V$.
\end{proof}

\section{Oscillators and the proof of the main theorem}\label{removal}
By Corollary~\ref{lift} and Lemma~\ref{correction}, it remains to show that
$\A_p$ has no nonzero quasi-primary vector satisfying either condition in
the lemma. We show that the existence of such a vector gives an oscillator
factor in $H_{\A_p}(t)$. We estimate its contribution by comparing the
characters at $t$ and $2t$.

\subsection{A sharp character bound}
Let $W$ be a M\"obius vertex algebra with nonnegative half-integral
weights, finite-dimensional homogeneous subspaces, $W(0)=\C\vac$ and
$L(1)W(1)=0$. Assume that $W$ is irreducible as a module over itself.
This holds for $\A_p$ by the vacuum coefficient argument in the proof of
Theorem~\ref{tangent}. Denote the vacuum coefficient by $\epsilon$.

\begin{lemma}\label{twotest}
For each $h$, the form
\begin{equation}\label{vacpair}
 (a,b)\longmapsto\epsilon(a_{2h-1}b)\qquad(a,b\in W(h))
\end{equation}
is nondegenerate. Let $B$ be any graded vertex subalgebra of $W$,
including $W$ itself. If $H_B(t)$ converges for $t>0$, then
\begin{equation}\label{sharp}
 H_B(2t)^2\leq H_B(t)\leq\exp(G_B/t).
\end{equation}
\end{lemma}

\begin{proof}
We first recall why $W=\Span\{b_jv\mid b\in W,j\in\Z\}$ for any nonzero
$v\in W$. Denote this span by $M$. For $a,b\in W$ choose $m$ as in
\eqref{iterate}. Taking $s=i-m$ and $n=j$ gives
\[
 a_i b_jv+\sum_{k\geq1}(-1)^k\binom{i-m}{k}a_{i-k}b_{j+k}v\in M,
\]
since the left hand side of \eqref{iterate} is in $M$. Since $b_jv=0$
for $j$ sufficiently large, descending induction on $j$, for all $i$ at
once, proves that $M$ is a submodule. By irreducibility $M=W$. In
particular some $b_jv$ has nonzero vacuum coefficient.

For a quasi-primary vector $a$ of weight $d>0$, that is, $L(1)a=0$, we have
\[
 L(1)T^ja=j(2d+j-1)T^{j-1}a\qquad(j\geq1).
\]
Thus $W$ is the direct sum of $\C\vac$ and the translates of a homogeneous
basis of the quasi-primary vectors of positive weights. Indeed the assertion
is clear through weight one. For $h>1$, the formula on the translates
already obtained makes $L(1)T$ invertible on $W(h-1)$, so
$W(h)=TW(h-1)\oplus\ker L(1)|_{W(h)}$.

For quasi-primary $a,b$ of weights $d,d'$ the coefficient
$\epsilon Y(a,z)b$ is proportional to $z^{-d-d'}$ if $d+d'$ is integral,
and zero otherwise. As $\epsilon L(1)=0$, M\"obius covariance gives
\[
 (z^2\partial_z+2dz)\epsilon Y(a,z)b=0.
\]
This forces $d=d'$ for a nonzero coefficient. Since $\epsilon T=0$,
translating the first or second argument amounts to applying $\partial_z$
or $-\partial_z$, respectively. Hence a nonzero quasi-primary $b$ must
pair nontrivially with a quasi-primary vector of the same weight, by the
first paragraph. In weight $h$ the summands coming from distinct
quasi-primary weights are mutually orthogonal. For $h=d+j$, $d>0$, the
pairing on $T^ja,T^jb$ is the one on $a,b$ multiplied by
\[
 (-1)^j\prod_{i=0}^{2j-1}(2d+i)\ne0.
\]
This proves the assertion, including the vacuum line where the form takes
value one on $(\vac,\vac)$.

We next prove the character inequality. Although we allow the pairing
on $B$ to be degenerate, the testing vector in the following argument
may be taken in $W$. To estimate $(\dim B(h))^2$ we use only negative
modes of vectors in $B(h)$ acting on $B(h)$. We claim that for $h>0$
the following map is injective (cf.~\cite{DM,L2}).
\begin{equation}\label{inject}
 \begin{aligned}
 B(h)\otimes B(h)&\longrightarrow\bigoplus_{j=1}^{2h}B(2h+j),\\
 a\otimes v&\longmapsto (a_{-j-1}v)_{j=1}^{2h}.
 \end{aligned}
\end{equation}
For $b\in W(h)$ apply \eqref{iterate} to $b,a,v$ with
\[
 m=2h,\qquad s=2h-1,\qquad n=-2h-1.
\]
Indeed $b_{2h+i}v=0$ for $i\geq0$ since its weight would be $-1-i$.
On the left of \eqref{iterate} the vector $b_{2h-1+i}a$ has weight $-i$,
so only $i=0$ contributes. As $m+n=-1$ and $b_{2h-1}a\in\C\vac$, we obtain
\[
 \epsilon(b_{2h-1}a)v=\sum_{i=0}^{2h-1}(-1)^i\binom{2h-1}{i}
                        b_{4h-1-i}a_{-2h-1+i}v.
\]
As $i$ runs from $0$ to $2h-1$, the index $-2h-1+i$ runs from $-2h-1$
to $-2$. Thus precisely the modes in \eqref{inject} occur. Hence for a
tensor $\sum_i a^i\otimes v^i$ in the kernel we have
\[
 \sum_i\epsilon(b_{2h-1}a^i)v^i=0\qquad(b\in W(h)).
\]
By the first assertion the functionals $a\mapsto\epsilon(b_{2h-1}a)$
exhaust $W(h)^*$ and hence restrict to all of $B(h)^*$. Thus the tensor
is zero. Notice that all the output spaces in \eqref{inject} lie in $B$,
even though $b$ is taken in $W$.

We apply \eqref{inject} to $B^{\otimes l}\subset W^{\otimes l}$. With
the diagonal M\"obius action, $L(1)$ still kills the weight one subspace.
In fact a tensor of weight one has either one factor of weight one or
two of weight $1/2$, with all other factors in $\C\vac$. For irreducibility,
take a nonzero vector in a submodule and let $h$ be the highest weight
occurring in its first factor. By nondegeneracy some $b\in W(h)$ makes
the mode $(b\otimes\vac^{\otimes(l-1)})_{2h-1}$ nonzero on this component.
It kills lower components and leaves the first factor equal to the vacuum.
Repeating in the other factors gives a nonzero multiple of $\vac^{\otimes l}$.

Put $d_l(h)=\dim(B^{\otimes l})(h)$. The tensor product grading gives
$\sum_h d_l(h)\e^{-th}=H_B(t)^l$. The weights on the right of \eqref{inject}
are distinct and at most $4h$. Applying the injection to the tensor
powers therefore gives
\[
 d_l(h)^2\leq\sum_{s\leq4h}d_l(s)\leq\e^{4th}H_B(t)^l.
\]
This also holds for $h=0$, since $d_l(0)=1$. Take square roots, multiply
by $\e^{-(2t+\delta)h}$ for $\delta>0$, and sum over $h$. Then
\[
 H_B(2t+\delta)^l\leq H_B(t)^{l/2}\sum_{h\in\frac12\N}\e^{-\delta h}.
\]
The geometric sum is independent of $l$. Taking $l$-th roots and letting
$l\to\infty$ gives $H_B(2t+\delta)\leq H_B(t)^{1/2}$. Letting
$\delta\downarrow0$ gives the first inequality by monotone convergence.
Iterating it gives the second, since
\[
 t\log H_B(t)\leq\limsup_{j\to\infty}2^{-j}t\log H_B(2^{-j}t)\leq G_B.
 \qedhere
\]
\end{proof}

\subsection{Removing the oscillators}\label{subsec:osc-factor}

Let $W$ be as above. For a quasi-primary vector $x$ of weight $\lambda=1$
or $3/2$, the corresponding condition in Lemma~\ref{correction} is $x_i=0$
on $W$ for $0\leq i<2\lambda-1$. We now determine the contribution of such
a vector to $H_W(t)$.

\begin{proposition}\label{osc}
Suppose that $G_W < \infty$ and $H_W(t)$ converges for all $t > 0$. Let $x
\ne 0$ be a quasi-primary vector of weight $\lambda = 1$ or $3/2$. Set $s
= 2\lambda-1$ and assume that $x_i = 0$ on $W$ for $0 \leq i < s$. Then
\begin{equation}\label{lost}
  H_W(t) \leq C t^{k(\lambda-1/2)}\e^{G_W/t}
    \quad (0 < t \leq 1),
    \qquad
    k = \begin{cases}
      1 & \text{if } x_sx \ne 0, \\
      2 & \text{if } x_sx = 0.
    \end{cases}
\end{equation}
\end{proposition}

\begin{proof}
We will factor the character as $H_W = P_\lambda^k H_D$, where
\[
  P_\lambda(t) = \prod_{j \geq 0}(1-\e^{-t(\lambda+j)})^{-1}
\]
and $D$ is a M\"obius vertex algebra satisfying the hypotheses of
Lemma~\ref{twotest}. We will see that $k=1$ if $x_sx\ne0$ and $k=2$
if $x_sx=0$. For $\lambda=3/2$, skew symmetry gives $x_2x=-x_2x$, so
$k=2$.

Choose a quasi-primary $y \in W(\lambda)$ with $x_sy = \vac$, using the
nondegeneracy on quasi-primary vectors in the proof of
Lemma~\ref{twotest}. If $x_sx \ne 0$, take $y$ proportional to $x$. The
commutator formula and the hypotheses on the low modes give
\begin{equation}\label{weyl}
  [x_m, y_n] = \binom{m}{s}\delta_{m+n, s-1}\Id.
\end{equation}
The same calculation with $x$ in place of $y$ shows that
$[x_m,x_n]=0$ unless $m+n=s-1$.

For $j\geq1$ put
\[
 D_j=\binom{s+j-1}{s}^{-1}x_{s+j-1},\qquad Q_j=y_{-j}.
\]
Then $[D_i,Q_j]=\delta_{ij}\Id$ and $[D_i,D_j]=0$. The operator $D_j$
lowers weight by $\lambda+j-1>0$, so it is locally nilpotent. Put
\[
 K_0=W,\qquad K_j=\bigcap_{i=1}^j\ker D_i,\qquad
 K=\bigcap_{j\geq1}K_j=\bigcap_{m\geq0}\ker x_m.
\]
The last equality uses the vanishing of the low modes. For $a\in K$ the
commutator formula gives $[x_m,Y(a,z)]=0$ for every $m$. Thus $K$ is a
graded vertex subalgebra, since it contains $\vac$ and is closed under
all products.

It is stable under the M\"obius operators by homogeneity and the identities
\[
 [L(1),x_m]=(2\lambda-2-m)x_{m+1},\qquad [T,x_m]=-mx_{m-1}.
\]

Both $D_j$ and $Q_j$ preserve $K_{j-1}$. On this space the relation
$[D_j,Q_j]=\Id$ gives
\begin{equation}\label{directkj}
 K_{j-1}=\bigoplus_{n\geq0}Q_j^n K_j.
\end{equation}
Indeed $D_j Q_j^n w=nQ_j^{n-1}w$ for $w\in K_j$ and $n\geq1$. For
$0\ne v\in K_{j-1}$ take $n$ largest with $D_j^nv\ne0$. Then
$D_j^nv\in K_j$ and $v-Q_j^nD_j^nv/n!$ is killed by $D_j^n$. Induction
gives the expansion. Applying the highest power of $D_j$ in a finite
relation proves uniqueness. Since $Q_j$ raises weight by $\lambda+j-1$,
we have
\[
 H_{K_{j-1}}(t)=(1-\e^{-t(\lambda+j-1)})^{-1}H_{K_j}(t).
\]
On $W(h)$ the operators $D_j$ vanish for $\lambda+j-1>h$, so $K_j(h)=K(h)$
for all sufficiently large $j$. Multiplying the identities gives

\[
 H_W(t)=P_\lambda(t)H_K(t).
\]
Thus the ordered monomials in the $y_{-j}$ applied to a homogeneous basis
of $K$ form a basis of $W$. No commutativity of the $y_{-j}$ is required.

To identify the radical of the vacuum pairing on $K$, put $S = \sum_{j
\geq 1}x_{-j}W$. A negative $x$-mode commutes past a field from $K$ and
has zero vacuum coefficient, so $S \subseteq K^\perp$ in each weight.

If $x_sx \ne 0$, the $y_{-j}$ are proportional to the $x_{-j}$, so the
expansion just proved gives $W = K\oplus S$. Nondegeneracy on $W$ now
gives $S = K^\perp$. The restricted form is nondegenerate, and we take $D
= K$.

Suppose next that $x_sx = 0$. Now $[x_m, x_n] = 0$ for all $m, n$. In
particular the negative $x$-modes preserve $K$. Put
\[
  J = \sum_{j \geq 1}x_{-j}K, \qquad D = K/J.
\]
The commutation with fields from $K$ makes $J$ an ideal, and the displayed
commutators with $L(1)$ and $T$ show that it is stable under the M\"obius
operators. For $[L(1),x_{-1}]$ use $x_0 K=0$. The negative $x$-modes commute with the ordered $y$-monomials
by \eqref{weyl}. Thus $S$ is spanned by these monomials on $J$, and
uniqueness of the expansion gives
\begin{equation}\label{intersect}
  K\cap\sum_{j \geq 1}x_{-j}W = J.
\end{equation}

For the second oscillator factor, reverse the roles of the two sets of
modes. By \eqref{weyl} the $y_{s+j-1}$ preserve $K$ and, after rescaling,
differentiate the commuting $x_{-j}$.

Indeed, \eqref{weyl} with a negative first index gives
\[
 [y_{s+i-1},x_{-j}]=-\binom{-j}s\delta_{ij}\Id\qquad(i,j\geq1).
\]
Choose homogeneous lifts of a basis of $D$ to $K$. Their $x_{-j}$-monomials
span $K$ by induction on weight.

To prove linear independence, suppose that there is a nontrivial linear
relation among these monomials. Write the coefficients as linear combinations
of the chosen lifts. Choose a monomial of least length $l$ with
nonzero coefficient. Apply the $l$ differentiations corresponding to its
factors and project to $D$. Every term still containing an $x_{-j}$ vanishes
in $D$. This includes all terms of higher length and all terms in
which a differentiation acts on a lift. Among monomials of length $l$,
only the chosen one has the prescribed multiplicities. Its image is the
projection of its coefficient multiplied by a product of factorials and
is nonzero, a contradiction. The argument works for any fixed order of
differentiation.

We have proved $H_K = P_\lambda H_D$. The same ordered $y$-monomials that
span $W$ over $K$ give a basis of $W/S$ when applied to a basis of $K/J$.
Consequently,
\begin{equation}\label{oscchar}
  H_W = P_\lambda H_K = P_\lambda^2 H_D, \qquad
    H_{W/(\sum_{j \geq 1}x_{-j}W)} = H_K.
\end{equation}
By the last equality in \eqref{oscchar} and the nondegeneracy of
\eqref{vacpair}, we have $S=K^\perp$ in each weight. It follows from
\eqref{intersect} that the radical of the restriction to $K$ is $J$.
Thus the induced form on $D$ is nondegenerate in this case as well.

In both cases $D$ is a M\"obius vertex algebra with nonnegative half-integral
weights and finite-dimensional homogeneous subspaces. Moreover, $D(0)=\C\vac$
and $L(1)D(1)=0$. The induced bilinear form is the vacuum pairing on $D$.
Let $v$ be a nonzero vector in a $D$-submodule of $D$, and let $h$ be the
largest weight of its nonzero homogeneous components. By nondegeneracy,
there is an $a\in D(h)$ such that $a_{2h-1}v$ is a nonzero multiple of
$\vac$, since this mode annihilates all components of weight less than $h$.
Thus $D$ is irreducible as a module over itself. Finally,
$H_D(t)\leq H_W(t)$, so $H_D(t)$ converges for $t>0$.

It remains to estimate the oscillator factors. Write $q=\e^{-t}$,
$A_a=1-q^a$ for $a>0$. We use
\[
 A_{(a+b)/2}^2-A_aA_b=(q^{a/2}-q^{b/2})^2\geq0.
\]
Separating even and odd indices gives
\[
 \frac{P_\lambda(2t)^2}{P_\lambda(t)}
    =\prod_{j\geq0}\frac{A_{2j+\lambda}A_{2j+1+\lambda}}{A_{2j+2\lambda}^2}.
\]
For $\lambda=1$ the $j$-th factor is
\[
 \frac{A_{2j+1}}{A_{2j+2}}\leq
       \left(\frac{A_{2j+1}}{A_{2j+3}}\right)^{1/2}.
\]
For $\lambda=3/2$ the same identity, used twice, gives
\[
 \frac{A_{2j+3/2}A_{2j+5/2}}{A_{2j+3}^2}
   \leq\frac{A_{2j+2}^2}{A_{2j+3}^2}\leq\frac{A_{2j+2}}{A_{2j+4}}.
\]
Multiplying for $0\leq j<N$ and letting $N\to\infty$, the products on the
right telescope to $(1-q)^{1/2}$ and $1-q^2$, respectively. In either case
\[
 P_\lambda(2t)^2/P_\lambda(t)\leq Ct^{\lambda-1/2}.
\]
Put $F(t)=\e^{-G_W/t}H_W(t)$ and $\gamma=k(\lambda-1/2)$. By \eqref{sharp}
applied to $W$ we have $F(t)\leq1$. Applying the first inequality of
\eqref{sharp} to $D$ gives
\[
 F(2t)^2\leq\left(\frac{P_\lambda(2t)^2}{P_\lambda(t)}\right)^k F(t)
       \leq C^k t^\gamma F(t).
\]
Replace $t$ by $t/2$ and iterate. Since $(t/2^j)^\gamma\leq t^\gamma$ for
$j\geq1$, we get
\[
 F(t)\leq(C^k t^\gamma)^{1-2^{-N}} F(t/2^N)^{2^{-N}}
       \leq(C^k t^\gamma)^{1-2^{-N}}.
\]
Letting $N\to\infty$ proves \eqref{lost}.
\end{proof}

\subsection{The closed points of \texorpdfstring{$X_V$}{XV}}
\begin{proof}[Proof of Theorem~\ref{main}]
It follows from \eqref{eta} that (ii) implies (i).
To prove the more general assertion, assume that
$[\omega]$ is algebraic in $A(V)$ and fix $p\in X_V$. By
Theorem~\ref{tangent} and its proof, $\A_p$ is irreducible as a module
over itself and $L_p(1)\A_p(1)=0$. By Theorem~\ref{comparison} and
Corollary~\ref{prefactor}, $H_{\A_p}(t)$ converges for $t>0$ and
$G_{\A_p}=G_V<\infty$.

In fact, by Proposition~\ref{origin}, Corollary~\ref{ranks} and
\eqref{sharp}, we have
\[
 c_1 H_V(t)\leq H_{\A_\varepsilon}(t)\leq H_{\A_p}(t)
    \leq\e^{G_V/t}\qquad(0<t\leq1),
\]
with $c_1>0$ independent of $p$. Thus the integer $k$ in the proof of
Proposition~\ref{thermal} for $W=V$ must be zero. Taking $y=2\pi/t$
there and adjusting the constants on a compact interval gives
\[
 C_1\e^{G_V/t}\leq H_V(t)\leq C_2\e^{G_V/t}\qquad(0<t\leq1)
\]
for some $C_1,C_2>0$.

Suppose that $x\in\A_p$ is a nonzero quasi-primary vector satisfying one
of the two conditions in Lemma~\ref{correction}. Let $\lambda$ be its
weight. By Proposition~\ref{osc}, for some $k\in\{1,2\}$ we have
\[
 \e^{-G_V/t}H_{\A_p}(t)\leq Ct^{k(\lambda-1/2)}
             \longrightarrow0\qquad(t\downarrow0).
\]
This contradicts Corollary~\ref{prefactor}. By Lemma~\ref{correction}
there exists $e=\omega+Tb\in E_4$ such that $e_0=T$.
Corollary~\ref{lift} now gives $p(\ker\eta_V)=0$. Thus $p$ factors
through $\gr A(V)$. For this $e$ the construction following
Proposition~\ref{symbol-lift} also gives a lift $\psi_s$ of $p$ that
annihilates the deformed circle products.

Moreover, $p(\omega)=p(e)=0$ since $pT=0$, and
$p(L(0)a)-p(b_0a)=p(e_1a)=0$ for every $a\in V$. As $p$ was arbitrary,
the Nullstellensatz gives $\ker\eta_V\subset\sqrt{(0)}$ and
$\bar\omega\in\sqrt{(0)}$ in $R(V)$. Since $\eta_V$ is surjective,
it induces the asserted isomorphism after reduction.

Finally, assume (i). Then $[\omega]$ is algebraic in $A(V)$, so
the preceding argument applies. Since $\gr A(V)$ is finite dimensional,
every homogeneous element of positive degree in $\gr A(V)$ is nilpotent.
It follows that $p=\varepsilon$. Let $f_1,\ldots,f_l$ be homogeneous
generators of positive degree of $R(V)$. Each $f_i$ vanishes at the only
closed point $\varepsilon$ of $X_V$. By the Nullstellensatz, $f_i^{N_i}=0$
for some positive integer $N_i$. Thus the monomials $\prod_i f_i^{j_i}$
with $0\leq j_i<N_i$ span $R(V)$. This proves (ii).
\end{proof}

\begin{remark}
Finite generation of $R(V)$ is used in the last step of the proof.
A commutative algebra generated by infinitely many nilpotent elements may
be infinite dimensional even if its maximal spectrum consists of a single
point. For a simple rational vertex operator algebra $V$ of CFT type, it
would suffice to prove that $\dim(R(V)_+/R(V)_+^2)<\infty$, where
$R(V)_+=\bigoplus_{n>0}R(V)_n$. Indeed, by induction on weight, homogeneous
representatives of a basis of this quotient generate $R(V)$. Thus $V$
would be finitely strongly generated and Theorem~\ref{main} would apply.
Finite generation of $V$ as a vertex operator algebra \cite{DZ} alone does
not give this conclusion.
\end{remark}

\section{Dimensions of \texorpdfstring{$A_n(V)$ and $A_{n,m}(V)$}{An(V) and An,m(V)}}\label{higher}
Throughout this section we assume that $V$ is simple and rational. We
study the relation between the growth of the character of $V$ and the
dimensions of the associative algebras $A_n(V)$ and the bimodules $A_{n,m}(V)$.

Recall that Dong, Li and Mason \cite{DLM2} introduced the associative
algebras $A_n(V)$, $n\geq0$, generalizing Zhu's algebra $A(V)=A_0(V)$
\cite{Z}. For any nonnegative integers $m$ and $n$, Dong and Jiang
\cite{DJ} constructed an $A_n(V)$-$A_m(V)$-bimodule $A_{n,m}(V)$ to
describe the action of $V$ from $M(m)$ to $M(n)$ for an admissible
$V$-module $M$. In particular, $A_{n,n}(V)=A_n(V)$ \cite[Proposition~4.6]{DJ}.

Huang \cite{H3} constructed an infinite matrix algebra $A^\infty(V)$
acting on the associated graded spaces of lower-bounded generalized
modules. Here we use the decomposition of $A_{n,m}(V)$ given in \cite{DJ}.

Let $M^1,\ldots,M^s$ be a complete set of representatives of the equivalence
classes of irreducible admissible $V$-modules with $M^1=V$.
Write $M^i=\bigoplus_{n\geq0}M^i(n)$
with $M^i(0)\ne0$. Set
\[
  v_i(n) = \dim M^i(n), \qquad b_{n, m} = \dim A_{n, m}(V), \qquad
    b_n = \dim A_n(V).
\]
We set $b_{n,m}=0$ if $n<0$ or $m<0$, and $b_n=0$ if $n<0$. By \cite[Theorem~4.16]{DJ},
\[
  A_{n, m}(V) \simeq
    \bigoplus_{i = 1}^s\bigoplus_{j = 0}^{\min(n, m)}
    \Hom_{\C}(M^i(m-j), M^i(n-j)).
\]
Taking dimensions and subtracting the corresponding formula for $b_{n-1,m-1}$, we obtain
\begin{equation}\label{mixed}
  b_{n, m}-b_{n-1, m-1} = \sum_i v_i(n)v_i(m), \qquad
    b_n-b_{n-1} = \sum_i v_i(n)^2.
\end{equation}

Set $v(n)=(v_1(n),\ldots,v_s(n))$. Then $b_{n,m}-b_{n-1,m-1}$ is the inner
product of $v(n)$ and $v(m)$. In particular, $b_n-b_{n-1}=\|v(n)\|_2^2$.

\begin{proposition}\label{higherresult}
Let $V$ be a simple rational vertex operator algebra of CFT type strongly
generated by $a^1,\ldots,a^l$ of positive weights $d_1,\ldots,d_l$,
respectively. For $t>0$, set
\begin{align*}
  Y(t) &= \left(\sum_{n, m \geq 0}
    (b_{n, m}-b_{n-1, m-1})\e^{-t(n+m)}\right)^{1/2}, \\
  Z(t) &= \sum_{n \geq 0}\sqrt{b_n-b_{n-1}}\e^{-tn}.
\end{align*}
Then there is a constant $C>0$ such that
\begin{equation}\label{hbound}
  H_V(t) \leq Y(t) \leq Z(t) \leq
    C H_V(t)\prod_{i = 1}^{l}\prod_{r = 1}^{d_i-1}
    (1-\e^{-tr})^{-1}.
\end{equation}
In particular, as $t\downarrow0$, both $\log Y(t)$ and $\log Z(t)$ differ from
$\log H_V(t)$ by $O(\log(1/t))$. The same conclusion holds with $H_V(t)$ replaced by $H_{\A_p}(t)$ for
any fixed $p\in X_V$.
\end{proposition}

\begin{proof}
By \eqref{mixed}, the two series have the form
\[
  Y(t) = \left\|\sum_{n \geq 0} \e^{-tn}v(n)\right\|_2, \qquad
    Z(t) = \sum_{n \geq 0}\e^{-tn}\|v(n)\|_2.
\]
Since the first coordinate of the vector sum is $H_V(t)$, the triangle
inequality and $\|v(n)\|_2 \leq \sum_i v_i(n)$ imply $H_V(t) \leq Y(t)
\leq Z(t) \leq \sum_i H_{M^i}(t)$. It remains to bound the character of a
module $M$ generated by its finite-dimensional lowest weight space $M(0)$. All inequalities may first be read for finite partial sums. The bound below gives convergence.

Filter $V$ by the sum of the weights of the generators in \eqref{strong}.
This is the usual increasing filtration on $V$ \cite{L3}. Similarly, filter
$M$ by the sum of the weights of the generators in arbitrary products of
their modes acting on $M(0)$. By the normal product formula for modules,
the modes of a vector of filtration degree $a$ raise the filtration degree
on $M$ by at most $a$. Since each commutator lowers the filtration degree,
the induced modes on $\gr M$ commute. Thus the normal product formula gives
$Y_{\gr M}(uv,z)=Y_{\gr M}(u,z)Y_{\gr M}(v,z)$, where $uv$ is the
commutative product in $\gr V$. Truncation and commutativity ensure that
each coefficient of this product is well defined. As in the proof of
Theorem~\ref{comparison}, the symbols of modes of nonpositive weight
change annihilate $\gr M$.

For a generator $a^i$ of weight $d_i$, the mode which raises the weight by
$r$ is the coefficient of $z^{r-d_i}$. Thus only the modes with
$1\leq r<d_i$ can contribute negative powers of $z$. Take the quotient of
$\gr M$ by the sum of the images of these finitely many modes.
The mode operators descend to this quotient since they commute.
On this quotient the fields of the generators are regular at zero, as are
their derivatives and products. Evaluation at zero therefore defines an
action of $\gr V$. Each remaining coefficient of a generating field is
the value at zero of a divided derivative. More precisely, if $u_i$
denotes the symbol of $a^i$, the coefficient of $z^j$ for $j\geq0$ acts by
the value of $Y_{\gr M}(T^ju_i/j!,z)$ at zero on the quotient. Its relative
degree is $d_i+j$. Hence the image of $M(0)$ generates the quotient as
a $\gr V$-module.

Lift a homogeneous basis of the quotient to $\gr M$. Since the omitted
operators commute and raise degree, induction on relative degree shows
that their monomials on these lifts span $\gr M$. The quotient is a
graded image of $\gr V\otimes M(0)$, and passage to the associated graded
preserves each homogeneous dimension. Consequently,
\[
  H_M(t) \leq (\dim M(0)) H_V(t)
    \prod_{i = 1}^{l}\prod_{r = 1}^{d_i-1}(1-\e^{-tr})^{-1}.
\]
Summing over the $M^i$ gives \eqref{hbound} with $C=\sum_i\dim M^i(0)$.
Since $1-\e^{-tr}\sim tr$ for each $r\geq1$ as $t\downarrow0$, the last
assertion follows from \eqref{hbound} and \eqref{compareestimate}.
\end{proof}

\bigskip
\noindent\textbf{Acknowledgment.} ChatGPT was used in developing and
checking the arguments and in preparing the manuscript.

\end{document}